\documentclass[10pt]{amsart}
\usepackage{amsfonts,amsmath,amssymb,amsthm,mathtools}
\usepackage{fancyhdr}
\usepackage[plainpages=false]{hyperref}

\allowdisplaybreaks[2]
\AtBeginDocument{\fontdimen3\font=.2em}

\numberwithin{equation}{section}
\newtheorem{prop}{Proposition}[section]
\newtheorem{theorem}[prop]{Theorem}
\newtheorem{lemma}[prop]{Lemma}
\newtheorem{cor}[prop]{Corollary}
\newtheorem{remark}[prop]{Remark}
\newtheorem{prob}[prop]{Problem}

\makeatletter
\renewcommand{\@defaultbiblabelstyle}[1]{[#1]}
\renewcommand{\@bibtitlestyle}{\section*{\refname}\vskip6mm}
\makeatother

\newcommand{\Ric}{\operatorname{Ric}}
\newcommand{\Rm}{\operatorname{Rm}}
\newcommand{\Vol}{\operatorname{Vol}}
\newcommand{\Div}{\operatorname{div}}
\newcommand{\Ent}{\operatorname{Ent}}
\newcommand{\D}{\mathcal D}
\newcommand{\N}{\mathcal N}
\newcommand{\E}[2]{\left\langle #1\right\rangle_{#2}}
\newcommand{\dV}{\,dV_g}

\newcommand{\HH}{\mathcal H}

\title[Ricci flatness of strongly $\kappa$-noncollapsed steady gradient K\"ahler--Ricci solitons]{Ricci flatness of strongly $\kappa$-noncollapsed steady gradient K\"ahler--Ricci solitons}
\author{Yuxing Deng$^{*}$ and Jiaran Zhang}
\date{\today}

\thanks {\raggedright * Supported by National Key R$\&$D Program of China 2022YFA1007600 and NSFC No.12571059.}

\address{Yuxing Deng\\School of Mathematics and Statistics, Beijing Institute of Technology,
Beijing, 100081, China\\
6120180026@bit.edu.cn}

\address{Jiaran Zhang\\School of Mathematics and Statistics, Beijing Institute of Technology,
Beijing, 100081, China\\
3120225739@bit.edu.cn}

\begin{document}
\begin{abstract}
In this paper, we introduce a generalized Nash entropy on the normalized steady gradient Ricci soliton. With the help of this generalized Nash entropy, we prove that a complete steady gradient K\"ahler--Ricci soliton
which is strongly $\kappa$-noncollapsed  is Ricci-flat.
 In complex dimension two, a complete $\kappa$-noncollapsed steady gradient K\"ahler--Ricci soliton is Ricci-flat. 
In complex dimension at least three, we give counterexamples. More precisely, there are non-Ricci-flat steady gradient K\"ahler--Ricci solitons which are $\kappa$-noncollapsed but not strongly $\kappa$-noncollapsed in dimension at least three.
\end{abstract}
\maketitle

\section{Introduction}
Let $(M^{2n},g,J)$ be a complete and connected K\"ahler manifold of
complex dimension $n$. We call $(M,g,J,f)$ a gradient
K\"ahler--Ricci soliton if in local holomorphic coordinates,
\begin{equation}\label{eq:kahler-soliton}
 R_{i\bar j}-\lambda g_{i\bar j}=\nabla_i\nabla_{\bar j}f,
 \qquad \nabla_{\bar i}\nabla_{\bar j}f=0.
\end{equation}
The soliton is
called shrinking, steady or expanding if $\lambda>0$,
$\lambda=0$ or $\lambda<0$, respectively.
Steady gradient K\"ahler--Ricci solitons arise naturally in the study of singularities of the K\"ahler--Ricci flow. Cao \cite[Proposition~3.1]{Cao04} proved that any Type II singularity model of the K\"ahler--Ricci flow with nonnegative holomorphic bisectional curvature and positive Ricci curvature is a steady K\"ahler--Ricci soliton, which is of gradient type on its universal cover.

The first nontrivial example of a steady gradient K\"ahler--Ricci soliton is Hamilton's cigar soliton $\Sigma$ on $\mathbb C$ \cite{Hamilton}. In higher dimensions, Cao \cite{Cao96} constructed a complete $U(n)$-invariant steady gradient K\"ahler--Ricci soliton on $\mathbb C^n$ with positive sectional curvature and a one-parameter family of complete steady gradient K\"ahler--Ricci solitons on the canonical line bundle over $\mathbb{CP}^{n-1}$. He conjectured that any complete steady gradient K\"ahler--Ricci soliton on $\mathbb C^n$ with positive sectional curvature must be isometric to his $U(n)$-invariant soliton up to scaling.

Apostolov and Cifarelli \cite{Ap-Ci-JDG} constructed several families of explicit steady gradient K\"ahler--Ricci solitons on $\mathbb C^n$. In particular, Apostolov and Cifarelli \cite[Corollary~1.3]{Ap-Ci-JDG} constructed a one-parameter family of complete $U(1)\times U(1)$-invariant steady gradient K\"ahler--Ricci solitons on $\mathbb C^2$ with positive sectional curvature. These solitons are not isometric to Cao's $U(2)$-invariant soliton and hence provide counterexamples to Cao's conjecture for $n=2$. Apostolov and Cifarelli \cite[Theorem~1.4]{Ap-Ci-JDG} also constructed families of irreducible complete steady gradient K\"ahler--Ricci solitons of Taub--NUT type on $\mathbb{C}^n$. Subsequently, Chan, Conlon and Lai \cite[Theorem~A]{chan-Colon-Lai} disproved Cao's conjecture for all $n\geq2$ by constructing complete $U(1)\times U(n-1)$-invariant, but not $U(n)$-invariant, steady gradient K\"ahler--Ricci solitons on $\mathbb C^n$ with positive curvature operator on real $(1,1)$-forms. There are also many constructions of steady gradient K\"ahler--Ricci solitons on more general complex manifolds, see \cite{BM,Cifarelli24,CD,DW,Yang12,Schafer21,Schafer23} and references therein.

Very recently, Zhang \cite{Zhang26} obtained a complete classification of steady gradient K\"ahler--Ricci solitons of complex dimension two with nonnegative holomorphic bisectional curvature. Zhang also constructed complete toric steady gradient K\"ahler--Ricci solitons on $\mathbb C^2$ whose holomorphic bisectional curvature changes sign. Tran \cite{Tran26} even studied the structure of complete steady gradient K\"ahler--Ricci solitons of complex dimension two by means of symplectic reduction without positivity assumption. 

In general, to check whether a Ricci soliton is a singularity model is difficult. Although there are quite a lot of examples of steady gradient K\"ahler--Ricci solitons, only the Eguchi-Hanson space has been verified that it may arise as the type II singularity model of a noncompact Ricci flow. We are interested in the following problem.
\begin{prob}\label{prob1}
   Whether there exists a non-Ricci-flat steady gradient K\"ahler--Ricci soliton that is a finite time blow up singularity model of a closed Ricci flow?
\end{prob}

We recall the two notions of noncollapsing
in \cite{CDM}. Let $V_p(r)=\Vol B_g(p,r)$.
Denote by $R$ and $\Rm$
the scalar curvature and the Riemann curvature tensor
of $g$, respectively. For $\kappa>0$, we say that
$(M,g)$ is $\kappa$-noncollapsed on all scales if
for any $p\in M$ and $r>0$,
\begin{equation}\label{ordinary}
 \sup_{B_g(p,r)}|\Rm|\leq r^{-2}
 \quad\Longrightarrow\quad V_p(r)\geq\kappa r^{2n}.
\end{equation}
We say that $(M,g)$ is strongly $\kappa$-noncollapsed
on all scales if for any $p\in M$ and $r>0$,
\begin{equation}\label{nc}
 \sup_{B_g(p,r)}R\leq r^{-2}
 \quad\Longrightarrow\quad V_p(r)\geq\kappa r^{2n}.
\end{equation}
 These two notions are particularly relevant to the study of singularity models of the Ricci flow, since singularity models are $\kappa$-noncollapsed by Perelman's noncollapsing theorem \cite{Perelman2002Entropy} and strongly $\kappa$-noncollapsed by \cite[Theorem 28.6 and Theorem 28.9]{CCGGIJKLLN2015}.

There are some negative evidences of Problem \ref{prob1}. Zhu and the first author \cite{DZ18} proved that any complete $\kappa$-noncollapsed steady gradient K\"ahler--Ricci soliton with nonnegative sectional curvature must be flat. Later on, they \cite{DZ} extended this rigidity result to the case of nonnegative holomorphic bisectional curvature. In complex dimension two, Chow, Ma and the first author \cite[Theorem~1.13]{CDM} proved that any complete $\kappa$-noncollapsed steady gradient K\"ahler--Ricci soliton with bounded curvature and nonnegative Ricci curvature outside a compact set must be Ricci-flat. Conlon, Hallgren and Ma \cite[Proposition 4.1]{CHM} proved that a steady gradient K\"ahler--Ricci soliton surface with bounded curvature arising as a Ricci flow singularity model is an ALE Calabi--Yau manifold. 
For compact K\"ahler surfaces, Conlon, Hallgren and Ma
\cite[Theorem~A]{CHM} proved the Type~I conjecture
for noncollapsed finite-time singularities, and
Cifarelli, Conlon, Hallgren and Zhang
\cite[Theorem~A]{CCHZ2026TypeI} extended this result
to all finite-time singularities. Jian and Song \cite{JS} obtained a Type I estimate for the scalar curvature in arbitrary complex dimension. These developments concern singularity formation on compact Kähler-Ricci flows. These results do not address Problem~\ref{prob1} for general Ricci flows on closed manifolds.

The above rigidity results suggest that noncollapsing or singularity model assumption may impose strong geometric restrictions on steady gradient K\"ahler--Ricci solitons. It is therefore natural to ask whether the curvature assumptions in these results can be removed. Our first result shows that the strong $\kappa$-noncollapsing condition alone forces a complete steady gradient K\"ahler--Ricci soliton to be Ricci-flat.

\begin{theorem}\label{thm}
Let $(M^{2n},g,J,f)$ be a complete connected steady gradient K\"ahler--Ricci soliton. If $(M,g)$ is strongly $\kappa$-noncollapsed, then it is Ricci-flat.
\end{theorem}
Theorem \ref{thm} gives a negative answer to Problem \ref{prob1}, combining with \cite[Theorem 28.6 and Theorem 28.9]{CCGGIJKLLN2015}.
\begin{cor}
    Any steady gradient K\"ahler--Ricci soliton that may arise as a singularity model of a closed Ricci flow is Ricci-flat.
\end{cor}

To prove Theorem \ref{thm}, we introduce the generalized Nash entropy on steady gradient Ricci solitons. The pointed Nash entropy, whose importance was first highlighted by Hein--Naber \cite{HeinNaber2014}, was subsequently developed systematically by Bamler \cite{Bamler2020Entropy}. Let $L=\Delta+\nabla_{\nabla f}$ and  $d\mu=e^f\dV$. Denote by $u(t,x,y)$ the minimal positive heat kernel
of $L$ with respect to $\mu$, where $t>0$ and $x,y\in M$. For any fixed $x\in M$, the generalized Nash entropy $\mathcal{N}_{x}(t)$ is defined by
\[
\mathcal{N}_{x}(t)
=-\int_{M}q_{t}\log q_{t}\,dV_{g}
-n\log(4\pi et),
\]
where $q_t(y)=e^{f(y)}u(t,x,y)$ and $f$ is the potential of the Ricci soliton. In Section \ref{sec:heat}, we show that $\mathcal{N}_{x}(t)$ is well-defined.
\begin{theorem}\label{thm:nash}
   Let $(M^m,g,f)$ be a complete steady gradient Ricci soliton with  normalization $R+|\nabla f|^2=1$. If $(M,g)$ is not Ricci-flat, then the generalized Nash entropy $\mathcal{N}_{x}(t)$ is well-defined, $\N_x(t)$ is nonincreasing and locally absolutely continuous on $(0,\infty)$. Moreover,
 $$\N_x(t)\leq C,$$
 where $C$ depends only on $m$.
\end{theorem}

Theorem \ref{thm:nash} is part of Theorem \ref{diss} in Section \ref{sec:heat}. Theorem \ref{diss} holds without assuming the complex structure. The Nash entropy can be used to give a volume growth upper bound for steady gradient Ricci solitons; see Corollary \ref{volume growth}.

We prove Theorem~\ref{thm} by contradiction.
Suppose that $(M^{2n},g,J,f)$ is not Ricci-flat.
Our proof relies on heat kernel estimates for $L$
and the monotonicity of the pointed Nash entropy.
The K\"ahler structure enters the proof through the
one-form $\alpha=(J\nabla f)^{\flat}$, which satisfies
$L\alpha=0$. We estimate its squared weighted $L^{2}$-distance $$a_x(t)=\inf_{h\in C_c^\infty(M)}\E{|\alpha-dh|^2}{t}$$
from exact
one-forms in terms of the entropy defect and the heat evolution of $R$.

It follows from this estimate that
\[
 S_o(T)\leq C_o+(n-b)\log T
\]
for some $b>0$. On the other hand, we use the strong
$\kappa$-noncollapsing condition to estimate from below
the volume of a superlevel set of $R$ at the first scale
where the volume lower bound fails. Combining this
observation with heat-kernel Harnack estimates at moving centers, we
 deduce a volume-growth lower bound of order
$T^{n(1-\delta)}$ at typical points. Thus,
\[
 \log\kappa+(1-p_T)n\log\frac{T^{1-\delta}}{2}
 \leq\int_M\log V_y(\sqrt T)\,d\nu_T(y)
 \leq S_o(T)+C,
 \]
where $p_T\to0$ as $T\to\infty$. Choosing $\delta$ sufficiently small and letting $T\to\infty$, we obtain a contradiction. Hence the soliton must be Ricci-flat.

In complex dimension two, the strong $\kappa$-noncollapsing assumption in Theorem~\ref{thm} can be weakened to the $\kappa$-noncollapsing condition. In particular, both curvature assumptions in \cite[Theorem~1.13]{CDM} can be removed.

\begin{theorem}\label{surface}
Let $(M^4,g,J,f)$ be a complete connected steady
gradient K\"ahler--Ricci soliton of complex dimension
two. If $(M,g)$ is $\kappa$-noncollapsed on all
scales, then it is Ricci-flat.
\end{theorem}

The dimension restriction in Theorem~\ref{surface}
is sharp. In Appendix~\ref{sec:examples}, we construct
non-Ricci-flat $\kappa$-noncollapsed steady gradient
K\"ahler--Ricci solitons in every complex dimension
$n\geq 3$, even with bounded curvature, nonnegative
Ricci curvature and exponentially decaying scalar
curvature.

\subsection*{Organization of the paper}

In Section~\ref{sec:heat}, we establish some basic
estimates for the heat kernel of $L$ and prove the
monotonicity of the normalized entropy.
In Section~\ref{sec:energy}, we study the weighted
$L^2$-distance of $\alpha$ from exact one-forms
and establish the key estimate in
Proposition~\ref{contract}.
In Section~\ref{sec:fixed}, we derive an improved
upper bound for the entropy at a fixed point of
positive scalar curvature. Under the strong
noncollapsing assumption, we also establish a lower
volume bound for a superlevel set of the scalar
curvature.
In Section~\ref{sec:end}, we compare the heat kernel
densities at different times and estimate the heat
kernel measure of the set of centers where the volume
lower bound fails. We then complete the proof of
Theorem~\ref{thm}.
In Section~\ref{sec:surface}, we establish a local
curvature estimate at points of small scalar curvature
in complex dimension two and prove
Theorem~\ref{surface}.
In Section~\ref{sec:examples}, we find simple examples
of non-Ricci-flat steady gradient K\"ahler--Ricci
solitons in complex dimension $n\geq3$, which is 
$\kappa$-noncollapsed,
but is not strongly $\kappa'$-noncollapsed.

\medskip
\noindent\textbf{Declaration of AI use.}
The main ideas of the paper were developed by the authors. The one-form estimates in Section \ref{sec:energy} were developed with the help of Chatgpt. The authors also used ChatGPT to assist with refining the proofs, as well as improving the language.     All  proofs presented in the  manuscript were  written and verified by the authors.  The authors take full responsibility for  the mathematical content of this paper.

\section{Heat estimates and volume growth}\label{sec:heat}

Throughout Sections~\ref{sec:heat}--\ref{sec:surface},
we assume that $(M^{2n},g,J,f)$ is a complete connected non-Ricci-flat
steady gradient K\"ahler--Ricci soliton. By the strong minimum principle,
$R>0$ on $M$. After rescaling the metric, we assume that
\begin{equation}\label{ids}
 \qquad R+|\nabla f|^2=1.
\end{equation}
In Section~\ref{sec:heat}, we only need to assume the soliton is a complete steady gradient Ricci soliton $(M^{m},g,f)$ with normalization (\ref{ids}) and $m=2n$. We only require $m$ to be a positive integer, while $n$ may not be an integer. Unless otherwise stated, all distances, volumes
and curvatures are taken with respect to $g$.

Let $L=\Delta+\nabla_{\nabla f}$, where $\Delta$
denotes the rough Laplacian on tensors. 
 Note that $$L=\Delta+\langle\nabla f,\nabla\cdot\rangle
=e^{-f}\Div_g(e^f\nabla\cdot).$$
Let $d\mu=e^f\dV$. Denote by $u(t,x,y)$ the minimal positive heat kernel
of $L$ with respect to $\mu$, where $t>0$ and $x,y\in M$.
Thus
\[
 \partial_t u(t,x,y)=L_yu(t,x,y)
\]
and, for any $h\in C_c^\infty(M)$,
\[
 \lim_{t\to0^+}\int_M u(t,x,y)h(y)\,d\mu(y)=h(x).
\]
Since $L$ is symmetric with respect to $\mu$, we have
$u(t,x,y)=u(t,y,x)$.

Let $P_t$ be the heat semigroup defined by
\[
 P_th(x)=\int_M u(t,x,y)h(y)\,d\mu(y)
\]
for any bounded measurable function $h$ on $M$.
Fix $x\in M$, let
\begin{align}\label{eq:q,l}
     u_t(y)=u(t,x,y),\qquad q_t(y)=e^{f(y)}u_t(y),
 \qquad \ell_t(y)=\log u_t(y).
\end{align}

Let $\nu_t$ be the measure on $M$ given by
\[
 d\nu_t=u_t d\mu=q_t dV_g.
\]
For simplicity, we write
\[
 \E{h}{t}:=P_th(x)=\int_M h\,d\nu_t.
\]
When the base point $x$ varies, we write $u_{t,x}$, $q_{t,x}$, $\ell_{t,x}$ and $\nu_{t,x}$.
Let $d_x=d_g(x,\cdot)$ be the distance function from $x$.

\begin{lemma}\label{bound of p_t}
For any $x\in M$ and $t>0$, we have
\[
0\leq P_t1(x)\leq 1.
\]
\end{lemma}

\begin{proof}
Choose an exhaustion of $M$ by relatively compact smooth domains
\[
\Omega_1\Subset\Omega_2\Subset\cdots\Subset M,
\qquad \bigcup_{j=1}^{\infty}\Omega_j=M.
\]
For each $j$, let $u_j(t,x,y)$ be the Dirichlet heat kernel of $L$ on $\Omega_j$ with respect to $\mu$, extended by zero outside $\Omega_j$. By the parabolic maximum principle,
\[
0\leq u_j\leq u_{j+1},
\]
and the minimal positive heat kernel is obtained as
\[
u(t,x,y)=\lim_{j\to\infty}u_j(t,x,y).
\]

Define the corresponding Dirichlet semigroup on $\Omega_j$ by
\[
P_t^{(j)}h(x)=\int_{\Omega_j}u_j(t,x,y)h(y)\,d\mu(y).
\]
The function $v_j(t,x)=P_t^{(j)}1(x)$ satisfies
\[
\partial_t v_j=Lv_j\quad\text{in }(0,\infty)\times\Omega_j,
\qquad v_j(0,x)=1\quad\text{in }\Omega_j,
\]
and $v_j=0$ on $(0,\infty)\times\partial\Omega_j$. Since the constant function $1$ satisfies $L1=0$, the parabolic comparison principle yields
\[
0\leq v_j(t,x)\leq 1.
\]
Consequently,
\[
\int_{\Omega_j}u_j(t,x,y)\,d\mu(y)=P_t^{(j)}1(x)\leq 1.
\]
Using $u_j\to u$ and the monotone convergence theorem, we obtain
\[
\begin{aligned}
P_t1(x)=\lim_{j\to\infty}\int_{\Omega_j}u_j(t,x,y)\,d\mu(y)
=\lim_{j\to\infty}P_t^{(j)}1(x)
\leq 1.
\end{aligned}
\]
Nonnegativity of $P_t1$ follows from $u\geq 0$. We complete the proof.
\end{proof}

By the mean curvature comparison theorem of Wei-Wylie
\cite[Theorem 1.1(a)]{WW09}, we obtain the following lemma.

\begin{lemma}\label{Ld}
For any $x\in M$, let $d_x=d_g(x,\cdot)$. Then
\[
Ld_x\leq \frac{2n-1}{d_x}+1
\]
away from $x$ in the barrier sense.
\end{lemma}

By Lemma \ref{Ld}, Lemma \ref{bound of p_t} can be improved as follows.

\begin{lemma}\label{lem:heat-moment}
For any $x\in M$ and $t>0$, we have
\[
P_t1(x)= \int_M u(t,x,y)\,d\mu(y)=1.
\]
Moreover,
\begin{equation}\label{moment}
 \int_M d_g^2(x,y)u(t,x,y)\,d\mu(y)
 \le C(t+t^2),
\end{equation}
where $C>0$ is a constant depending only on $n$.
\end{lemma}
\begin{proof}
Fix $x\in M$. By Lemma \ref{Ld}, we have
\begin{equation}\label{eq:distance-square}
 Ld_x^2\leq 4n+2d_x
\end{equation}
in the distributional sense.

For each integer $j\geq1$, choose a smooth nondecreasing
concave function $\rho_j:[0,\infty)\to[0,\infty)$ such that
\[
 \rho_j(s)=
 \begin{cases}
 s, & 0\leq s\leq j,\\
 c_j, & s\geq 2j,
 \end{cases}
\]
where $c_j\geq j$. Let $F_j=\rho_j(d_x^2)$.
By \eqref{eq:distance-square}, we have
\begin{align}\label{1}
    LF_j
 \leq \rho_j'(d_x^2)(4n+2d_x)
 \leq 4n+2\sqrt{F_j} 
\end{align}
in the distributional sense. Here we have used
$0\leq\rho_j'\leq1$ and the concavity of $\rho_j$, which
implies
\[
 s(\rho_j'(s))^2\leq s\rho_j'(s)\leq\rho_j(s).
\]

Define
\[
 W_j(t)=c_j-P_t(c_j-F_j)(x).
\]
Since $P_t1(x)\leq1$ due to Lemma \ref{bound of p_t}, we have
\begin{equation}\label{eq:Wj}
 W_j(t)=P_tF_j(x)+c_j(1-P_t1(x))
 \geq P_tF_j(x)\geq0.
\end{equation}
Moreover, $W_j(0)=0$.

Note that $c_j-F_j$ is compactly supported. By the symmetry of $L$ with respect to $\mu$, we obtain
\begin{align*}
 W_j'(t)
 =&-\int_M(c_j-F_j)Lu_t\,d\mu\\
 =&\int_M LF_j u_td\mu\\
 \le&4n \int_M u_td\mu +2\int_M \sqrt{F_j}u_td\mu\\
 \le& 4n+2\sqrt{P_tF_j}\sqrt{P_t1}\\
 \leq& 4n+2\sqrt{W_j(t)},
\end{align*}
where \eqref{1}, Lemma \ref{bound of p_t}, Cauchy--Schwarz
inequality  and \eqref{eq:Wj} are used.

Let $A_j(t)=\sup_{0\leq s\leq t}W_j(s)$. It follows that
\[
 A_j(t)\leq4nt+2t\sqrt{A_j(t)}
 \leq4nt+\frac12A_j(t)+2t^2.
\]
Hence
\[
 W_j(t)\leq A_j(t)\leq8nt+4t^2.
\]
Consequently, by \eqref{eq:Wj},
\[
 c_j(1-P_t1(x))\leq 8nt+4t^2
\]
and
\[
 P_tF_j(x)\leq 8nt+4t^2.
\]
By taking $j\to\infty$, we have $$P_t1(x)=1.$$
Finally, since $F_j\to d_x^2$ pointwise,
we have
\[
 \int_M d_g^2(x,y)u(t,x,y)\,d\mu(y)
 \leq\liminf_{j\to\infty}P_tF_j(x)
 \leq 8nt+4t^2,
\]
by Fatou's lemma.
The proof is complete.
\end{proof}

\begin{lemma}\label{lem:relative-volume}
Let $v(r)=\int_0^r s^{2n-1}e^{2s}\,ds$ for $r>0$.
Then for any $x\in M$ and $0<r_1\leq r_2$, we have
\begin{equation}\label{relativevolume}
 \frac{V_x(r_2)}{V_x(r_1)}
 \leq\frac{v(r_2)}{v(r_1)}.
\end{equation}
In particular, we have $V_x(r)\leq Cr^{2n}e^{2r}$ for any $r>0$, where $C$ is a positive constant depending
only on $n$.
\end{lemma}

\begin{proof}
By Lemma \ref{Ld}, we have
\[
 \Delta d_x\leq\frac{2n-1}{d_x}+2.
\]
Let $A_x(r,\theta)$ be the volume density in geodesic
polar coordinates centered at $x$. Along each minimizing
radial geodesic, we have
\[
 \frac{\partial}{\partial r}\log A_x(r,\theta)
 \leq\frac{2n-1}{r}+2.
\]
Hence, $\frac{A_x(r,\theta)}{r^{2n-1}e^{2r}}$ is nonincreasing in $r$ before the cut time. Extending $A_x(r,\theta)$ by zero beyond the cut time and integrating
over the unit sphere in $T_xM$, we obtain
\eqref{relativevolume}. Moreover, we have
\[
 V_x(r)\leq 2n\omega_{2n}\int_0^r s^{2n-1}e^{2s}\,ds
 \leq\omega_{2n}r^{2n}e^{2r},
\]
where $\omega_{2n}$ is the volume of the Euclidean unit
ball in $\mathbb R^{2n}$.
\end{proof}
For a time-dependent function $h$, write $h_s=h(s,\cdot)$ and
$\mathcal D h_s=\partial_s h_s+Lh_s$.
We set $P_0h=h$ and $\langle h\rangle_0=h(x)$.
We also use the heat kernel formula for $P_th(x)$ when
$h\geq0$ or $P_t|h|(x)<\infty$.

\begin{lemma}\label{lem:heat-evolution}
For any $x\in M$ and $t>0$, we have
\begin{equation}\label{eq:heat-potential}
 P_tf(x)=f(x)+t.
\end{equation}
Let $0\leq a<b$ and let $h:[a,b]\times M\to\mathbb R$
be a bounded continuous function which is smooth on
$(a,b)\times M$.
Suppose that $\mathcal D h_s\geq-k(s)$ on $M$ for a.e.\
$s\in(a,b)$, where $k\in L^1([a,b])$ is nonnegative.
Then for every $x\in M$, the function $s\mapsto P_sh_s(x)$
is absolutely continuous on $[a,b]$, and
\begin{equation}\label{eq:heat-evolution}
 P_bh_b(x)-P_ah_a(x)
 =\int_a^b P_s(\mathcal D h_s)(x)\,ds.
\end{equation}
Moreover,
\begin{equation}\label{eq:heat-conditional}
 P_{b-a}h_b(x)-h_a(x)
 =\int_a^b P_{s-a}(\mathcal D h_s)(x)\,ds.
\end{equation}
\end{lemma}

\begin{proof}
We first prove \eqref{eq:heat-evolution}. Fix $x\in M$. Choose an exhaustion of $M$ by relatively compact smooth domains
\[
\Omega_1\Subset\Omega_2\Subset\cdots\Subset M,
\qquad \bigcup_{j=1}^{\infty}\Omega_j=M.
\] We also assume that $\partial \Omega_j$ is smooth. Denote by $u_j$ and $P_s^{(j)}$
the Dirichlet heat kernel and semigroup of $L$ on $\Omega_j$
with respect to $\mu$. Let $P_0^{(j)}=\mathrm{Id}$.
For $a<s<b$, we have
\[
 \frac{d}{ds}P_s^{(j)}h_s(x)
 =P_s^{(j)}(\mathcal D h_s)(x)
 +\int_{\partial\Omega_j}h_s\,\partial_{\nu_y}u_j(s,x,y)
 \,e^{f(y)}\,d\sigma_g(y),
\]
where $\nu$ is the outward unit normal.
Since $u_j\geq0$ and $u_j=0$ on $\partial\Omega_j$,
we have $\partial_{\nu_y}u_j\leq0$.
Applying the same formula to $1$ and integrating over
$[c,d]\subset(a,b)$, we obtain
\[
 \begin{aligned}
 &\left|P_d^{(j)}h_d(x)-P_c^{(j)}h_c(x)
 -\int_c^d P_s^{(j)}(\mathcal D h_s)(x)\,ds\right|\leq\|h\|_\infty
 \big(P_c^{(j)}1(x)-P_d^{(j)}1(x)\big).
 \end{aligned}
\]
In particular, since $P_s^{(j)}1\leq1$, we have
\[
 0\leq\int_c^d P_s^{(j)}(\mathcal D h_s+k(s))(x)\,ds
 \leq 2\|h\|_\infty+\|k\|_{L^1([a,b])}.
\]

By the continuity of $h$ on $[a,b]\times\overline{\Omega_j}$, both $P_s^{(j)}h_s(x)$ and $P_s^{(j)}1(x)$ are continuous in $s$ on $[a,b]$.
Since $\mathcal D h_s+k(s)\geq0$ and
$0\leq k(s)P_s^{(j)}1(x)\leq k(s)$ for a.e.\ $s\in(a,b)$,
the same estimates hold on $[a,b]$ for each fixed $j$.

By construction, the Dirichlet heat kernels $u_j$, extended by zero, converge to $u$. Hence
$P_s^{(j)}1(x)\to P_s1(x)=1$ for $s\geq0$.
Thus the boundary contribution tends to zero.
Letting $j\to\infty$, we have
\eqref{eq:heat-evolution} and
$\int_a^b P_s(|\mathcal D h_s|)(x)\,ds<\infty$.
Since \eqref{eq:heat-evolution} holds on every subinterval
of $[a,b]$, $P_s h_s(x)$ is absolutely continuous in $s$.
\eqref{eq:heat-conditional} follows by applying
\eqref{eq:heat-evolution} to $h_{a+\tau}$ on $[0,b-a]$.

Finally, since $|f(y)|\leq |f(x)|+d_g(x,y)$, we have $P_t|f|(x)<\infty$.
Let $f_m=m\sin(f/m)$ for $m\geq1$. Since $Lf=1$ and
$|\nabla f|\leq1$, we have
\[
 Lf_m=\cos(f/m)-m^{-1}\sin(f/m)|\nabla f|^2,
 \qquad |Lf_m|\leq2.
\]
Applying \eqref{eq:heat-evolution} to $h_s=f_m$
on $[0,t]$ yields
\[
 P_tf_m(x)-f_m(x)=\int_0^t P_s(Lf_m)(x)\,ds.
\]
Since $|f_m|\leq|f|$, $f_m\to f$ and $Lf_m\to1$,
\eqref{eq:heat-potential} follows by dominated convergence.
\end{proof}
\begin{lemma}\label{lem:heat-inequalities}
For any $x\in M$, $t>0$ and $h\in W^{1,2}(\nu_t)$, we
have
\begin{equation}\label{lsi}
\int_M h^2\,d\nu_t
 -\left(\int_M h\,d\nu_t\right)^2
 \leq 2t\int_M|\nabla h|^2\,d\nu_t,
 \Ent_{\nu_t}(h^2)
 \leq 4t\int_M|\nabla h|^2\,d\nu_t,
\end{equation}
where, for a nonnegative integrable function $F$ on $M$,
\[
 \Ent_{\nu_t}(F)
 =\int_M F\log F\,d\nu_t
 -\left(\int_M F\,d\nu_t\right)
  \log\left(\int_M F\,d\nu_t\right).
\]
Moreover, for any $y,z\in M$ and $t>0$, we have
\begin{equation}\label{logh}
 P_t(\log h)(z)
 \leq\log(P_t h(y))+\frac{d_g^2(y,z)}{4t}
\end{equation}
for any positive measurable function $h$ for which
$P_t h(y)<\infty$ and $P_t(|\log h|)(z)<\infty$, and
\begin{equation}\label{ph}
 (P_t h(z))^p
 \leq P_t(h^p)(y)
 \exp\left(\frac{p\,d_g^2(y,z)}{4(p-1)t}\right)
\end{equation}
for any $p>1$ and any nonnegative measurable function
$h$.
\end{lemma}

\begin{proof}
By the Bakry--\'Emery gradient estimate, we have $|\nabla P_t h|\leq P_t|\nabla h|$ for any bounded $C^1$ function $h$ with bounded gradient,
see \cite[pp.~527--528, (ii)]{Wang}.
We record a consequence of \eqref{eq:heat-evolution}.
Let $F_s$ be smooth on $(0,t)\times M$ with both $F_s$ and
$\mathcal D F_s$ bounded. Then for any smooth curve $\gamma$
in $M$,
\[
 \frac{d}{ds}(P_sF_s)(\gamma(s))
 =P_s(\mathcal D F_s)(\gamma(s))
 +\langle\nabla P_sF_s,\dot\gamma(s)\rangle_{\gamma(s)}
 \quad (0<s<t).
\]
Indeed, $(s,y)\mapsto u(s,y,\cdot)$ is continuous in $L^1(\mu)$
for $s>0$, by smoothness and conservation of mass. This follows
by applying dominated convergence to the minimum of two heat
kernels, one of which is fixed. Hence $P_s(\mathcal D F_s)(y)$
is jointly continuous in $(s,y)$. The formula follows by
splitting the difference quotient into a time increment at
$\gamma(s+\delta)$ and a spatial increment at time $s$,
and applying \eqref{eq:heat-evolution} to the former.

We first prove \eqref{lsi} for $h\in C_c^\infty(M)$.
Fix $t>0$. For $0<s<t$, we have
\[
 \frac{d}{ds}P_s\big((P_{t-s}h)^2\big)
 =2P_s|\nabla P_{t-s}h|^2
 \leq2P_t|\nabla h|^2,
\]
where we have used Cauchy--Schwarz inequality. Integrating from $0$ to $t$ gives $P_t(h^2)-(P_t h)^2\leq2tP_t|\nabla h|^2$.
For $\epsilon>0$, let $G_s=P_{t-s}(h^2+\epsilon)$. Then we have
\[
 |\nabla G_s|^2
 \leq4\big(P_{t-s}(|h||\nabla h|)\big)^2
 \leq4G_sP_{t-s}|\nabla h|^2.
\]
Since $(\partial_s+L)G_s=0$, we obtain
\[
 \frac{d}{ds}P_s(G_s\log G_s)
 =P_s\left(\frac{|\nabla G_s|^2}{G_s}\right)
 \leq4P_t|\nabla h|^2.
\]
Letting $\epsilon\to0^+$ gives the second inequality in
\eqref{lsi}. By approximation with compactly supported
smooth functions in $W^{1,2}(\nu_t)$, the inequalities
extend to all $h\in W^{1,2}(\nu_t)$.

Assume that $h$ is smooth, bounded away from zero and constant
outside a compact set. Let $G_s=P_{t-s}h,\  0\leq s\leq t$.
Let $\gamma:[0,t]\to M$ be a constant-speed minimizing
geodesic from $y$ to $z$. Then we have
\[
 \frac{d}{ds}P_s(\log G_s)(\gamma(s))
 \leq-P_s|\nabla\log G_s|^2
       +|\dot\gamma|P_s|\nabla\log G_s|
 \leq\frac{|\dot\gamma|^2}{4},
\]
where all heat averages on the right-hand side are
evaluated at $\gamma(s)$. Integrating from $0$ to $t$
gives
\[
 P_t(\log h)(z)-\log(P_t h(y))
 \leq\frac{d_g^2(y,z)}{4t}.
\]

To prove \eqref{ph}, let $\gamma:[0,t]\to M$ be a
constant-speed minimizing geodesic from $z$ to $y$.
Similarly, for $p>1$, we have
\[
 \frac{d}{ds}P_s(G_s^p)(\gamma(s))
 \geq p(p-1)P_s(G_s^{p-2}|\nabla G_s|^2)-p|\dot\gamma|
 P_s(G_s^{p-1}|\nabla G_s|)
 \geq-\frac{p|\dot\gamma|^2}{4(p-1)}
 P_s(G_s^p).
\]
Thus
\[
 \frac{d}{ds}\log P_s(G_s^p)(\gamma(s))
 \geq-\frac{p|\dot\gamma|^2}{4(p-1)},
\]
and
\[
 (P_t h(z))^p
 \leq P_t(h^p)(y)
 \exp\left(\frac{p\,d_g^2(y,z)}{4(p-1)t}\right).
\]
By smooth approximation, \eqref{logh} and \eqref{ph} hold
for bounded measurable functions with a positive lower bound.
For any nonnegative measurable function $h$, let
$h_j=\min\{h,j\}+j^{-1}$. Applying \eqref{ph} to $h_j$
and passing to the limit gives \eqref{ph} by Fatou's lemma
and dominated convergence. If $h>0$, $P_th(y)<\infty$ and
$P_t(|\log h|)(z)<\infty$, the same approximation gives
\eqref{logh} by dominated convergence.
\end{proof}
\begin{lemma}\label{lem:volume-contraction}
For any nonnegative measurable function $h$ on $M$ and
$t>0$, we have
\begin{equation}\label{mass}
 \int_M P_t h\,dV_g\leq\int_M h\,dV_g.
\end{equation}
\end{lemma}
\begin{proof}
Since $Lf=1$ and $R+|\nabla f|^2=1$, we have
\[
 L(e^{-f})=e^{-f}(|\nabla f|^2-Lf)=-Re^{-f}\leq0.
\]
Let $\bigcup_{j=1}^\infty\Omega_j=M$ and let $P_t^{(j)}$ be the Dirichlet heat semigroup of $L$ on $\Omega_j$. By the parabolic comparison principle, $P_t^{(j)}(e^{-f})\leq e^{-f}$ on $\Omega_j$.
Letting $j\to\infty$, we obtain $P_t(e^{-f})\leq e^{-f}$.
By symmetry of the heat kernel and Tonelli's theorem,
\[
 \int_M P_th\,dV_g
 =\int_M hP_t(e^{-f})\,d\mu
 \leq\int_M he^{-f}\,d\mu
 =\int_M h\,dV_g.
\]
\end{proof}

In the end of this section, we consider the Nash entropy $\N_x(t)$ and the volume growth. Let
\[
 S_x(t)=-\int q_t\log q_t\dV,\qquad
 A_t=\nabla^2\ell_t+\frac{g}{2t},
\]
where $q_t$ and $\ell_t$ are defined in (\ref{eq:q,l}). Then, the generalized Nash entropy $\N_x(t)$ is defined by 
\[
\qquad
 \N_x(t)=S_x(t)-n\log(4\pi e t).
\]
Let $U_x(t)=P_tR(x)$ and $Q_x(t)=P_t|\Ric|^2(x)$. Applying Lemma~\ref{lem:heat-evolution} to $h_s=-R$,
we obtain
\begin{equation}\label{ric}
 U_x(a)-U_x(b)=2\int_a^b Q_x(t)\,dt
\end{equation}
for any $0\leq a<b$. In particular, $U_x(0)=R(x)$ and
$Q_x\in L^1_{\mathrm{loc}}([0,\infty))$.

For each $x\in M$ and each positive integer $j$, choose
$\chi_j\in C_c^\infty(M)$ such that $0\leq\chi_j\leq1$,
$\chi_j=1$ on $B_g(x,j)$,
$\operatorname{supp}\chi_j\subset B_g(x,2j)$
and $|\nabla\chi_j|\leq C/j$.

\begin{lemma}\label{lem:fisher-information}
For any $x\in M$ and $t>0$, we have
\begin{equation}\label{eq:fisher-bound}
0\leq U_x(t)\leq I_x(t)
:=\big\langle |\nabla\log q_t|^2+R\big\rangle_t
\leq\frac{n}{t}.
\end{equation}
Moreover, setting
\[
\mathcal I_x(t):=
\int_M\frac{|\nabla u_t|^2}{u_t}\,d\mu,
\]
we have
\begin{equation}\label{eq:fisher-relation}
I_x(t)=\mathcal I_x(t)-1.
\end{equation}
Let $\psi\in C_c^\infty(M)$ with
$\int_M\psi^2\,d\mu=1$ and set $v_t=P_t(\psi^2)$.
Then, for any $b>0$,
\begin{equation}\label{eq:fisher-dissipation}
\int_M\frac{|\nabla v_b|^2}{v_b}\,d\mu
+2\int_0^b\int_M
|\nabla^2\log v_t|^2v_t\,d\mu\,dt
\leq 4\int_M|\nabla\psi|^2\,d\mu.
\end{equation}
\end{lemma}

\begin{proof}
For $t>0$, let
\[
w_t=\frac{|\nabla v_t|^2}{v_t},
\qquad
I_v(t)=\int_M w_t\,d\mu-1.
\]
By Lemma~\ref{lem:heat-moment}, $\int_M v_t\,d\mu=1$.
By the Cauchy--Schwarz inequality, we have $w_t\leq 4P_t|\nabla\psi|^2$.
In particular, $w_t$ is bounded and
$\int_M w_t\,d\mu\leq
4\int_M|\nabla\psi|^2\,d\mu$.

Since
$\int_M|\nabla v_t|\,d\mu\leq(I_v(t)+1)^{1/2}$,
we have
\[
\int_M\langle\nabla f,\nabla v_t\rangle\,d\mu
=-\lim_{j\to\infty}\int_M v_t
\big(\chi_j Lf+
\langle\nabla\chi_j,\nabla f\rangle\big)\,d\mu
=-1.
\]
Thus,
\[
I_v(t)=\int_M
\big(|\nabla\log v_t+\nabla f|^2+R\big)
v_t\,d\mu\geq0.
\]

By Bochner's formula,
$(\partial_t-L)w_t=-2v_t|\nabla^2\log v_t|^2$.
For any $0<a<b$, applying \eqref{eq:heat-evolution} to
$h_s=w_{b-s}$ on $[0,b-a]$ gives
\[
P_{b-a}w_a-w_b
=2\int_0^{b-a}
P_s\big(v_{b-s}|\nabla^2\log v_{b-s}|^2\big)\,ds.
\]
Integrating over $M$ with respect to $\mu$, we obtain
\begin{equation}\label{eq:fisher-identity}
I_v(b)+2\int_a^b\int_M
|\nabla^2\log v_t|^2v_t\,d\mu\,dt=I_v(a).
\end{equation}
Since $I_v(a)\leq4\int_M|\nabla\psi|^2\,d\mu-1$,
letting $a\to0^+$ gives
\eqref{eq:fisher-dissipation}.

By \eqref{eq:fisher-identity},
$\int_M|\nabla^2\log v_t|^2v_t\,d\mu<\infty$
for a.e.\ $t>0$.
Integrating by parts using $\chi_j$ and letting
$j\to\infty$, we obtain
\[
\int_M(\Delta\log v_t)v_t\,d\mu
=-\int_M\big(
|\nabla\log v_t|^2+
\langle\nabla f,\nabla\log v_t\rangle
\big)v_t\,d\mu
=-I_v(t)
\]
for a.e.\ $t>0$.
It follows from \eqref{eq:fisher-identity} and
the Cauchy--Schwarz inequality that
\[
-I_v'(t)=2\int_M|\nabla^2\log v_t|^2v_t\,d\mu
\geq\frac{I_v(t)^2}{n}
\]
for a.e.\ $t>0$.
Thus $0\leq I_v(t)\leq n/t$.

 Choose $\varphi_j\in C_c^\infty(B_g(x,1/j))$
with $\int_M\varphi_j^2\,d\mu=1$.
By the symmetry and smoothness of the heat kernel,
$P_t(\varphi_j^2)\to u_t$ smoothly on compact
subsets of $(0,\infty)\times M$.
By Fatou's lemma, we have
\[
\mathcal I_x(t)\leq1+\frac{n}{t}.
\]
Since $\int_M|\nabla u_t|\,d\mu
\leq\mathcal I_x(t)^{1/2}$,
the same integration by parts gives
$\langle\langle\nabla f,\nabla\ell_t\rangle
\rangle_t=-1$.
By $\log q_t=\ell_t+f$ and
$R+|\nabla f|^2=1$, we obtain
\eqref{eq:fisher-relation}.
Consequently,
$$0\leq U_x(t)\leq I_x(t)\leq n/t.$$
\end{proof}
In the following, we will show that $\N_x(t)$ is well-defined and uniformly bounded from above.

\begin{theorem}\label{diss}
For any $x\in M$, the function $\N_x$ is nonincreasing
and locally absolutely continuous on $(0,\infty)$,
with $\N_x\leq C$, where $C$ depends only on $n$.
Moreover,
\begin{equation}\label{fisher}
 S'_x(t)=I_x(t)\quad\text{a.e.},
\end{equation}
and
\begin{equation}\label{dissip}
 \int_t^{8t}s^2\E{|A_s|^2}{s}\,ds
 \leq8t\big(\N_x(8t)-\N_x(16t)\big).
\end{equation}
Furthermore, for any $a,t>0$, we have
\begin{equation}\label{vol}
 \log V_x(a\sqrt t)\leq S_x(t)+\frac{a^2}{4}.
\end{equation}
\end{theorem}

\begin{proof}
Fix $0<a<b$. By Lemmas~\ref{lem:heat-moment} and \ref{lem:fisher-information}, we have
\[
\int_M u_a\,d\mu=1,\qquad
4\int_M|\nabla\sqrt{u_a}|^2\,d\mu
=\mathcal I_x(a)<\infty.
\]
Hence $\sqrt{u_a}\in W^{1,2}(\mu)$.
Choose $\psi_j\in C_c^\infty(M)$ with
$\int_M\psi_j^2\,d\mu=1$ such that
$\psi_j\to\sqrt{u_a}$ in $W^{1,2}(\mu)$.
Let $v_t^{(j)}=P_{t-a}(\psi_j^2)$ for $t\geq a$.
By Lemma~\ref{lem:heat-moment},
\[
\sup_{t\geq a}
\|v_t^{(j)}-u_t\|_{L^1(\mu)}
\leq\|\psi_j^2-u_a\|_{L^1(\mu)}\to0.
\]
By local parabolic regularity, $v_t^{(j)}\to u_t$
smoothly on compact subsets of $(a,\infty)\times M$.
Applying (\ref{eq:fisher-dissipation}) to $v_t^{(j)}$ with time shifted
by $a$ and using Fatou's lemma, we obtain
\begin{equation}\label{restart}
I_x(b)+2\int_a^b
\langle|\nabla^2\ell_t|^2\rangle_t\,dt
\leq I_x(a),
\end{equation}
where we have used (\ref{eq:fisher-relation}).

In particular,
$\langle|\nabla^2\ell_t|^2\rangle_t<\infty$
for a.e.\ $t>0$.
Integrating by parts using $\chi_j$ and
letting $j\to\infty$, we obtain
\begin{equation}\label{trace}
\langle\Delta\ell_t\rangle_t
=-\langle|\nabla\ell_t|^2+
\langle\nabla f,\nabla\ell_t\rangle\rangle_t
=-I_x(t)
\end{equation}
for a.e.\ $t>0$.

Fix $t>0$, let $k_j=\max\{-j,\min\{j,\log q_t\}\}$ and $m_j=\E{k_j}{t}$. By \eqref{lsi} and Lemma \ref{lem:fisher-information}, we have
$\E{(k_j-m_j)^2}{t}\leq 2n$.
For any compact ball $B$ with $\nu_t(B)>0$, we have
\[
 |m_j|\leq\sup_B|\log q_t|+
 \left(\frac{2n}{\nu_t(B)}\right)^{1/2}.
\]
Thus $\sup_j\E{k_j^2}{t}<\infty$ and $\log q_t\in L^2(\nu_t)$. Since $f\in L^2(\nu_t)$, $\ell_t=\log q_t-f\in L^2(\nu_t)$.
For $j\geq2$, let $\Phi_j(v)=\int_0^v
 \big(1+\log\max\{j^{-1},\min\{s,j\}\}\big)\,ds$.
Then $\Phi_j(0)=0$ and $\Phi_j'$ is bounded and Lipschitz. Moreover $\Phi_j''(v)=v^{-1}\mathbf{1}_{(1/j,j)}(v)$ a.e.
By $\partial_tu_t=Lu_t$, we obtain
\[
 \int_M\Phi_j(u_a)\,d\mu-\int_M\Phi_j(u_b)\,d\mu
 =\int_a^b\int_M\Phi_j''(u_t)|\nabla u_t|^2\,d\mu\,dt.
\]
Since $|\nabla\chi_k|\leq C/k$ and
$\int_M|\nabla u_t|\,d\mu\leq\mathcal I_x(t)^{1/2}$, we have
\[
 \left|\int_a^b\int_M\Phi_j'(u_t)
 \langle\nabla\chi_k,\nabla u_t\rangle\,d\mu\,dt\right|
 \leq\frac{C}{k}\|\Phi_j'\|_\infty
 \int_a^b\mathcal I_x(t)^{1/2}\,dt\to0
\]
as $k\to\infty$ for each fixed $j$.
By $|\Phi_j(v)|\leq Cv(1+|\log v|)$ and letting $j\to\infty$, we obtain
\begin{equation}\label{eq:entropy-integral}
 \int_M u_a\log u_a\,d\mu-\int_M u_b\log u_b\,d\mu
 =\int_a^b\mathcal I_x(t)\,dt.
\end{equation}

Combining \eqref{eq:entropy-integral} with \eqref{eq:heat-potential}
and \eqref{eq:fisher-relation}, we obtain
\[
 S_x(b)-S_x(a)
 =\int_a^b(\mathcal I_x(t)-1)\,dt
 =\int_a^b I_x(t)\,dt.
\]
Thus $S_x$ is locally absolutely continuous and $S_x'(t)=I_x(t)$ a.e.
By Lemma~\ref{lem:fisher-information},
we have $\mathcal N_x'(t)=I_x(t)-n/t\leq0$
a.e. Hence $\mathcal N_x$ is nonincreasing.

We next prove \eqref{dissip}. Let $D(t)=n/t-I_x(t)$.
By \eqref{restart} and Tonelli's theorem,
\[
 \begin{aligned}
 2\int_a^b s^2\E{|\nabla^2\ell_s|^2}{s}\,ds
 &\leq a^2(I_x(a)-I_x(b))
 +2\int_a^b s(I_x(s)-I_x(b))\,ds\\
 &=a^2I_x(a)-b^2I_x(b)+2\int_a^b sI_x(s)\,ds.
 \end{aligned}
\]
Since $A_s=\nabla^2\ell_s+g/(2s)$, it follows from
\eqref{trace} that
\begin{equation}\label{square}
 b^2D(b)-a^2D(a)
 \geq2\int_a^b s^2\E{|A_s|^2}{s}\,ds.
\end{equation}
For any $t>0$ and $b\geq8t$, taking $a=t$ in
\eqref{square} and using $D(t)\geq0$, we obtain
\[
 D(b)\geq\frac{2}{b^2}
 \int_t^{8t}s^2\E{|A_s|^2}{s}\,ds.
\]
Integrating over $b\in[8t,16t]$ and using
$D(b)=-\N_x'(b)$ a.e. gives \eqref{dissip}.

It remains to prove the upper bound for $\N_x$ and the
volume estimate. By Jensen's inequality,
\[
 S_x(t)\leq\frac{1}{t}P_t(d_x^2)(x)
 +\log\int_M e^{-d_x^2/t}\,dV_g.
\]
By Lemma~\ref{lem:relative-volume}, for $0<t\leq1$,
\[
 \int_M e^{-d_x^2/t}\,dV_g
 =\int_0^\infty\frac{2r}{t}e^{-r^2/t}V_x(r)\,dr
 \leq Ct^n.
\]
Thus Lemma~\ref{lem:heat-moment} gives
$S_x(t)\leq C+n\log t$ for $0<t\leq1$.
Since $\N_x$ is nonincreasing, we have $\N_x\leq C$
on $(0,\infty)$.

Finally, since $\log q_t\in L^1(\nu_t)$,
applying \eqref{logh} to $q_t$ gives
\[
 -S_x(t)\leq\log P_tq_t(z)+\frac{a^2}{4}
\]
for almost every $z\in B_g(x,a\sqrt t)$.
Integrating over $B_g(x,a\sqrt t)$ and using
\eqref{mass}, we obtain
\[
 V_x(a\sqrt t)\exp\left(-S_x(t)-\frac{a^2}{4}\right)
 \leq\int_M P_tq_t\,dV_g\leq1.
\]
This proves \eqref{vol}.
\end{proof}

\begin{remark}
    All the preceding results in this section are valid for a steady gradient Ricci soliton $(M,g,f)$ with normalization (\ref{ids}). The complex structure is not necessary.
\end{remark}
As a consequence of Theorem~\ref{diss}, we have the following volume growth result.

\begin{cor}\label{volume growth}
    Let $(M^m,g,f)$ be a complete steady gradient Ricci soliton with  normalization (\ref{ids}). Then, for any $x\in M$ and $r>0$, we have
    \begin{align}
        V_x(r)\le C_m r^m,\notag
    \end{align}
    where $C_m$ is a constant depending only on $m$.
\end{cor}
\begin{proof}
    By taking $a=1$ and $t=r^2$ in (\ref{vol}), we get the desired volume growth upper bound.
\end{proof}

\section{The one-form estimate}\label{sec:energy}
 For any smooth one-form $\beta$
on $M$, we define
$$\Div_\mu\beta=\Div_g(\beta^\sharp)+\beta(\nabla f).$$
Since $\nabla J=0$ and $\nabla^2f=\Ric$ is
$J$-invariant, $K=J\nabla f$ is a Killing vector
field. Let $\alpha=K^\flat$. Then
\begin{equation}\label{alpha}
 |\alpha|^2=1-R,\qquad |\nabla\alpha|^2=|\Ric|^2,
 \qquad |d\alpha|^2=2|\Ric|^2,\qquad \Div_\mu\alpha=0.
\end{equation}
For any smooth function $h$ on $M$, we have
\[
 (Ldh)_i=\nabla_iLh+
 (\Ric-\nabla^2f)_{ij}\nabla^jh=\nabla_iLh.
\]
Since $\alpha=-df\circ J$, $\nabla J=0$ and $Lf=1$,
we obtain $L\alpha=0$.

 For the heat kernel based at $x$, let
\begin{equation}\label{defa}
 a_x(t)=\inf_{h\in C_c^\infty(M)}\E{|\alpha-dh|^2}{t}.
\end{equation}
Throughout this section, we fix $x\in M$ and omit the
subscript $x$ from the notation. The main result in this section is the following estimate.

\begin{prop}\label{contract}
For any $t>0$, let
$\delta_t=\N(8t)-\N(16t)$. Then
\begin{equation}\label{con}
 a(t)\leq40\delta_t^{1/3}a(8t)
 +\frac{4}{\log 2}\big(U(t)-U(2t)\big).
\end{equation}
Moreover, $0\leq a(t)\leq1$ for any $t>0$, and
\begin{equation}\label{mono}
 R(x)\leq a(t)+U(t)\leq a(T)+U(T)
\end{equation}
for any $0<t<T$. In particular, $a(t)$ is nondecreasing in $t$.
\end{prop}

The proof of Proposition~\ref{contract} is divided into the
following four subsections. We first prove \eqref{mono} and
then establish the estimates needed for the proof of \eqref{con}.
\subsection{Evolution from the terminal time}
Let $T>0$, $h\in C_c^\infty(M)$ and
\[
 h_s=P_{T-s}h,\quad
 \beta_s=\alpha-dh_s,\quad
 w_s=P_{T-s}(|\beta_T|^2+\zeta),\qquad 0\le s\le T,\quad \zeta>0 .
\]
Set $\D=\partial_s+L$. We have $\D\beta=0$, $\D w=0$ and
\begin{equation}\label{evol}
 \D|\beta|^2=2|\Ric|^2+2|\nabla^2h_s|^2,\qquad
 \D\bigl(|\beta|^2+R\bigr)=2|\nabla^2h_s|^2 .
\end{equation}

Since $K$ is a Killing vector field, we have
$\nabla_i\alpha_j=-\nabla_j\alpha_i$. It follows from the
symmetry of $\nabla^2h_s$ that
$\langle\nabla\alpha,\nabla^2h_s\rangle=0$.
By the gradient estimate, $|\beta_s|\leq1+\|\nabla h\|_\infty$.
For $0\leq s<T$, applying \eqref{eq:heat-conditional} to
$|\beta_\tau|^2$ on $[s,T]$ and using \eqref{evol}, we obtain
\[
 P_{T-s}(|\beta_T|^2)-|\beta_s|^2
 =2\int_s^T P_{\tau-s}
 \big(|\Ric|^2+|\nabla^2h_\tau|^2\big)\,d\tau\geq0.
\]
Thus $|\beta_s|^2\leq P_{T-s}(|\beta_T|^2)\leq w_s$
for $0\leq s\leq T$. Moreover, by \eqref{evol} and
\eqref{eq:heat-evolution}, the function
$\E{|\beta_s|^2+R}{s}$ is nondecreasing for $s\in [0,T]$. In particular, $R(x)\leq\E{|\beta_T|^2+R}{T}$.
Since $h_s$ and $dh_s$ are bounded, approximating $h_s$
by $\chi_jh_s$ gives $a(s)\leq\E{|\beta_s|^2}{s}$.
Thus, for any $0<t<T$, we have
\[
 a(t)+U(t)\leq\E{|\beta_t|^2+R}{t}
 \leq\E{|\alpha-dh|^2+R}{T}.
\]
Taking the infimum over $h\in C_c^\infty(M)$, we obtain
$a(t)+U(t)\leq a(T)+U(T)$. Similarly, comparing the values
at $s=0$ and $s=t$ with terminal time $t$, we obtain
$R(x)\leq a(t)+U(t)$, which proves \eqref{mono}.

\begin{lemma}\label{lem:beta4}
For any $T>0$ and $h\in C_c^\infty(M)$, let
$\beta_s=\alpha-dP_{T-s}h$. Then
\begin{equation}\label{beta4}
 \|\beta_s\|_{L^4(\nu_s)}^2
 \leq\E{|\beta_T|^2}{T},\qquad 0<s\leq T/3.
\end{equation}
\end{lemma}

\begin{proof}
For any $\epsilon>0$, let
$G_s=(|\beta_s|^2+\epsilon)^{1/2}$ and $p(s)=1+T/s$.
Since $\D\beta_s=0$ and $|\nabla G_s|\leq|\nabla\beta_s|$,
we have
\[
 G_s\D G_s=|\nabla\beta_s|^2-|\nabla G_s|^2\geq0.
\]
Writing $p=p(s)$, we obtain
\[
 \D(G_s^p)\geq p'G_s^p\log G_s
 +p(p-1)G_s^{p-2}|\nabla G_s|^2.
\]
Fix $0<r<T$. Since $G_s$ is bounded above and bounded away
from zero, $p'G_s^p\log G_s$ is bounded on $[r,T]\times M$.
By Lemma~\ref{lem:heat-evolution},
$s\mapsto\E{G_s^p}{s}$ is absolutely continuous on $[r,T]$.
Integrating the preceding inequality and using
\eqref{eq:heat-evolution}, we obtain
\[
 \int_r^T\E{|\nabla(G_s^{p/2})|^2}{s}\,ds<\infty,
\]
since $p\geq2$ and
$|\nabla(G_s^{p/2})|^2=(p^2/4)G_s^{p-2}|\nabla G_s|^2$.
Thus $G_s^{p/2}\in W^{1,2}(\nu_s)$ for a.e.\ $s\in[r,T]$.
Consequently,
\[
 \frac{d}{ds}\log\|G_s\|_{L^p(\nu_s)}
 \geq\frac{p'\Ent_{\nu_s}(G_s^p)}{p^2\E{G_s^p}{s}}
 +(p-1)\frac{\E{G_s^{p-2}|\nabla G_s|^2}{s}}
 {\E{G_s^p}{s}}
\]
for a.e. $s\in[r,T]$.

Applying \eqref{lsi} to $G_s^{p/2}$, we have
$$\Ent_{\nu_s}(G_s^p)\leq sp^2\E{G_s^{p-2}|\nabla G_s|^2}{s}.$$
Since $p'=-(p-1)/s$, it follows that
$\|G_s\|_{L^{p(s)}(\nu_s)}$ is nondecreasing in $s$.
Thus, for any $0<s\leq T/3$, we have
\[
 \|G_s\|_{L^4(\nu_s)}
 \leq\|G_s\|_{L^{p(s)}(\nu_s)}
 \leq\|G_T\|_{L^2(\nu_T)},
\]
where we have used $p(s)\geq4$ and $p(T)=2$.
Letting $\epsilon\to0^+$ yields \eqref{beta4}.
\end{proof}

\subsection{The weighted divergence}
Let $\Div_{\nu_s}\beta=\Div_\mu\beta+\langle d\ell_s,\beta\rangle$ and $\sigma_s=\Div_{\nu_s}\beta_s$, $H_s=s\sigma_s$. For a symmetric tensor $B$, $B\beta$ denotes the one-form obtained by
contraction with $\beta^\sharp$.

\begin{lemma}\label{div}
For every $0<r<T$,
\begin{equation}\label{weighted}
 \E{\frac{H_r^2}{w_r}}{r}
 \le \E{\frac{H_T^2}{w_T}}{T}
      +2\int_r^T s^2\E{|A_s|^2}{s}\,ds .
\end{equation}
\end{lemma}
\begin{proof}
Since $\Div_\mu\alpha=0$ and $\D h_s=0$, we have
$\Div_\mu\beta_s=-Lh_s$ and $\D\Div_\mu\beta_s=0$.
Moreover, 
\[
 \Div_\mu(\nabla^2\ell_s)
 =dL\ell_s+(\Ric-\nabla^2f)(\nabla\ell_s,\cdot)
 =dL\ell_s.
\]
Since $Ld\ell_s=dL\ell_s$, we obtain
$\D d\ell_s=2\Div_{\nu_s}(\nabla^2\ell_s)$.
Together with $\D\beta_s=0$, we have
\begin{align*}
 \D\sigma_s
 =2\langle\Div_{\nu_s}(\nabla^2\ell_s),\beta_s\rangle
 +2\langle\nabla^2\ell_s,\nabla\beta_s\rangle=2\Div_{\nu_s}\big((\nabla^2\ell_s)\beta_s\big).
\end{align*}
Recalling that $H_s=s\sigma_s$ and
$A_s=\nabla^2\ell_s+g/(2s)$, we have
\begin{equation}\label{divid}
 \D H_s=2s\Div_{\nu_s}(A_s\beta_s).
\end{equation}

Fix $0<r<T$. For each positive integer $j$, let
$\eta_j(z)=2j(\sqrt{j^2+z^2}-j)$. Then
$0\leq\eta_j(z)\leq z^2$, $\eta_j(z)\to z^2$ as
$j\to\infty$ and $0\leq\eta_j''\leq2$.
Set $z_s=H_s/w_s$ and $F_s=w_s\eta_j(z_s)$.
Since $\D w_s=0$, it follows from \eqref{divid} that
\begin{align*}
 \D F_s
 =2s\Div_{\nu_s}\big(\eta_j'(z_s)A_s\beta_s\big)
 +\eta_j''(z_s)\big(w_s|dz_s|^2
 -2s\langle A_s\beta_s,dz_s\rangle\big).
\end{align*}
By $|\beta_s|^2\leq w_s$,
we have
\[
 w_s|dz_s|^2-2s\langle A_s\beta_s,dz_s\rangle
 \geq-\frac{s^2}{w_s}|A_s\beta_s|^2
 \geq-s^2|A_s|^2.
\]
Consequently,
\begin{equation}\label{eq:truncated-div}
 \D F_s\geq2s\Div_{\nu_s}\big(\eta_j'(z_s)A_s\beta_s\big)
 -2s^2|A_s|^2.
\end{equation}

Let $\chi_k$ be the cutoff functions defined before Lemma \ref{lem:fisher-information}.
Since $\partial_su_s=Lu_s$, we have
\[
 \frac{d}{ds}\E{\chi_kF_s}{s}
 =\E{\chi_k\D F_s}{s}
 +\E{\langle d\chi_k,dF_s-F_s\,d\ell_s\rangle}{s}.
\]
Applying \eqref{eq:truncated-div} and integrating by parts
with respect to $\nu_s$, we obtain
\begin{align*}
 \frac{d}{ds}\E{\chi_kF_s}{s}
 \geq-2s^2\E{\chi_k|A_s|^2}{s}
 \quad+\E{\langle d\chi_k,dF_s-F_s\,d\ell_s
 -2s\eta_j'(z_s)A_s\beta_s\rangle}{s}.
\end{align*}

By \eqref{eq:fisher-bound}, \eqref{eq:fisher-relation}
and \eqref{restart},
\[
 \sup_{r\leq s\leq T}\E{|d\ell_s|^2}{s}<\infty,\qquad
 \int_r^T\E{|\nabla^2\ell_s|^2+|A_s|^2}{s}\,ds<\infty.
\]
Since $\D(|\beta_s|^2+w_s^2)=2|\nabla\beta_s|^2+2|dw_s|^2$ and Lemma~\ref{lem:heat-evolution}, we have
\[
 \int_r^T\E{|\nabla\beta_s|^2+|dw_s|^2}{s}\,ds<\infty.
\]
Moreover, $Lh_s=P_{T-s}Lh$ and $|dLh_s|\leq\|dLh\|_\infty$ by the gradient estimate. Then we have
\[
 |dH_s|\leq T\big(|dLh_s|+|\beta_s||\nabla^2\ell_s|
 +|d\ell_s||\nabla\beta_s|\big).
\]
It follows from the Cauchy--Schwarz inequality that
$\sup_{r\leq s\leq T}\E{H_s^2}{s}<\infty$ and
$\int_r^T\E{|dH_s|}{s}\,ds<\infty$.

For each fixed $j$, since $|\eta_j'|\leq2j$ and
$|\eta_j(z)-z\eta_j'(z)|\leq2j^2$, we have
$|F_s|\leq2j|H_s|$ and
$|dF_s|\leq2j|dH_s|+2j^2|dw_s|$.
Thus,
\[
 \int_r^T\left|\E{\langle d\chi_k,dF_s-F_s\,d\ell_s
 -2s\eta_j'(z_s)A_s\beta_s\rangle}{s}\right|\,ds
 \longrightarrow0
\]
as $k\to\infty$. Integrating over $[r,T]$ and letting
$k\to\infty$, we obtain
\[
 \E{F_r}{r}\leq\E{F_T}{T}
 +2\int_r^T s^2\E{|A_s|^2}{s}\,ds.
\]
Since $0\leq F_s\leq H_s^2/\zeta\in L^1(\nu_s)$ for $s=r,T$
and $F_s\to H_s^2/w_s$ as $j\to\infty$, \eqref{weighted}
follows from the dominated convergence theorem.
\end{proof}

\subsection{A smooth cutoff}
Fix $t>0$ and set $T=8t$. For any $h\in C_c^\infty(M)$
and $\zeta>0$, let $B=\E{|\beta_T|^2}{T}+\zeta$.
By the semigroup property, we have $\E{w_s}{s}=B$
for any $0<s\leq T$.
The constants in the following estimates are independent
of $h$ and $\zeta$.
\begin{lemma}\label{cutoff}
For any $\Lambda\geq1$, let
$\xi_s=\Lambda B/(\Lambda B+w_s)$.
Then for any $s\in[t,2t]$, we have
\begin{equation}\label{tail}
 \xi_s^2w_s\leq\frac{\Lambda B}{4},\qquad
 \E{\xi_s^2|\beta_s|^2}{s}\geq a(t)-B\sqrt{\frac{2}{\Lambda}}.
\end{equation}
Moreover,
\begin{equation}\label{cut}
 \int_t^{2t}\E{|\beta_s|^2|d\xi_s|^2}{s}\,ds
 \leq\frac{B}{\sqrt{2\Lambda}}.
\end{equation}
\end{lemma}

\begin{proof}
By Lemma~\ref{lem:heat-moment}, for any $0<s\leq T$, we have
\[
 \E{w_s}{s}=P_sP_{T-s}(|\beta_T|^2+\zeta)(x)
 =\E{|\beta_T|^2}{T}+\zeta=B.
\]
Since $(\Lambda B+w_s)^2\geq4\Lambda B w_s$, we have
$\xi_s^2w_s\leq\Lambda B/4$. Moreover,
$0\leq1-\xi_s^2\leq2w_s/(\Lambda B)$, which implies
$\E{1-\xi_s^2}{s}\leq2/\Lambda$.

Since $2t<T/3$, by the Cauchy--Schwarz inequality
and \eqref{beta4}, we obtain
\[
 \E{(1-\xi_s^2)|\beta_s|^2}{s}
 \leq\E{1-\xi_s^2}{s}^{1/2}\E{|\beta_s|^4}{s}^{1/2}
 \leq B\sqrt{\frac{2}{\Lambda}}.
\]
Together with $\E{|\beta_s|^2}{s}\geq a(s)\geq a(t)$,
this proves \eqref{tail}.

 Since $\D w_s=0$, we have $\D\xi_s=2|d\xi_s|^2/\xi_s$ and hence
$\D(\xi_s^2)=6|d\xi_s|^2$. By
Lemma~\ref{lem:heat-evolution}, 
\begin{equation}\label{eq:xi-energy}
 \int_t^{2t}\E{|d\xi_s|^2}{s}\,ds
 =\frac16\big(\E{\xi_{2t}^2}{2t}-\E{\xi_t^2}{t}\big)
 \leq\frac{1}{3\Lambda}.
\end{equation}

Let $b_s=|\beta_s|^2$. Then $\D b_s=2|\nabla\beta_s|^2$
and $|db_s|^2\leq4b_s|\nabla\beta_s|^2$. It follows that
\begin{align*}
 \D(\xi_s^2b_s^2)
 &\geq6b_s^2|d\xi_s|^2+3\xi_s^2|db_s|^2
 +8\xi_sb_s\langle d\xi_s,db_s\rangle\\
 &=3\left|\xi_sdb_s+\frac43b_s d\xi_s\right|^2
 +\frac23b_s^2|d\xi_s|^2\\
 &\geq\frac23b_s^2|d\xi_s|^2.
\end{align*}
Applying Lemma~\ref{lem:heat-evolution} and \eqref{beta4}, we obtain
\begin{equation}\label{eq:xi-beta-energy}
 \int_t^{2t}\E{|\beta_s|^4|d\xi_s|^2}{s}\,ds
 \leq\frac32\E{|\beta_{2t}|^4}{2t}
 \leq\frac32 B^2.
\end{equation}
Finally, by the Cauchy--Schwarz inequality,
\eqref{eq:xi-energy} and \eqref{eq:xi-beta-energy}, we have
\[
 \int_t^{2t}\E{|\beta_s|^2|d\xi_s|^2}{s}\,ds
 \leq\left(\frac{1}{3\Lambda}\right)^{1/2}
 \left(\frac32 B^2\right)^{1/2}
 =\frac{B}{\sqrt{2\Lambda}}.
\]
This proves \eqref{cut}.
\end{proof}

\subsection{Proof of Proposition~\ref{contract}}

To complete the proof of Proposition~\ref{contract}, we first
establish the following approximation lemma.

\begin{lemma}\label{lem:approx}
For any $T>0$, there exists a sequence
$h_j\in C_c^\infty(M)$ such that
\begin{equation}\label{approx}
 \E{|\alpha-dh_j|^2}{T}\to a(T),\qquad
 \|\Div_{\nu_T}(\alpha-dh_j)\|_{L^2(\nu_T)}\to0.
\end{equation}
\end{lemma}
\begin{proof}
Let $k=\Div_{\nu_T}\alpha$ and $\HH h=\Div_{\nu_T}(dh)$.
Since $\Div_\mu\alpha=0$ and $|\alpha|\leq1$, it follows
from \eqref{eq:fisher-bound} and \eqref{eq:fisher-relation} that
\[
 \E{k^2}{T}=\E{\langle d\ell_T,\alpha\rangle^2}{T}
 \leq\E{|d\ell_T|^2}{T}\leq1+\frac{n}{T}.
\]
Moreover, integrating by parts with the cutoff functions
$\chi_i$ defined before Lemma \ref{lem:fisher-information}, we obtain
$\E{k}{T}=-\lim_{i\to\infty}\E{\langle d\chi_i,\alpha\rangle}{T}=0$.

We claim that $\HH(C_c^\infty(M))$ is dense in
$\{v\in L^2(\nu_T):\E{v}{T}=0\}$.
Indeed, let $v\in L^2(\nu_T)$ satisfy
$\E{v\HH h}{T}=0$ for any $h\in C_c^\infty(M)$.
By local elliptic regularity, $v$ is smooth and $\HH v=0$.
Multiplying this equation by $\chi_i^2v$ and integrating
by parts, we obtain
\[
 \E{\chi_i^2|dv|^2}{T}
 \leq4\E{v^2|d\chi_i|^2}{T}
 \leq\frac{C}{i^2}\E{v^2}{T}.
\]
Letting $i\to\infty$, we conclude that $v$ is constant.
Since $\E{\HH h}{T}=0$ for any $h\in C_c^\infty(M)$,
the claim follows.

Thus, we choose $h_j\in C_c^\infty(M)$ such that
$\HH h_j\to k$ in $L^2(\nu_T)$. Set
$\sigma_j=\Div_{\nu_T}(\alpha-dh_j)=k-\HH h_j$.
Then $\E{\sigma_j}{T}=0$ and
$\|\sigma_j\|_{L^2(\nu_T)}\to0$.

For any $h\in C_c^\infty(M)$, let $\varphi=h-h_j$.
Then we have
\[
 \E{|\alpha-dh|^2}{T}
 =\E{|\alpha-dh_j|^2}{T}+\E{|d\varphi|^2}{T}
 +2\E{\varphi\sigma_j}{T}.
\]
By the Cauchy--Schwarz inequality and the Poincar\'e
inequality in \eqref{lsi}, we obtain
\begin{align*}
 2|\E{\varphi\sigma_j}{T}|
 &=2|\E{(\varphi-\E{\varphi}{T})\sigma_j}{T}|\\
 &\leq2\sqrt{2T}\E{|d\varphi|^2}{T}^{1/2}
 \E{\sigma_j^2}{T}^{1/2}\\
 &\leq\E{|d\varphi|^2}{T}+2T\E{\sigma_j^2}{T}.
\end{align*}
Consequently, taking the infimum over $h\in C_c^\infty(M)$
and using \eqref{defa}, we obtain
\[
 0\leq\E{|\alpha-dh_j|^2}{T}-a(T)
 \leq2T\E{\sigma_j^2}{T}\to0.
\]
This proves \eqref{approx}.
\end{proof}

In the end, we prove Proposition~\ref{contract}.
\begin{proof}[Proof of Proposition~\ref{contract}]
It remains to prove \eqref{con}. Fix $t>0$ and let $T=8t$.
By Lemma~\ref{lem:approx}, there exists a sequence
$h_j\in C_c^\infty(M)$ satisfying \eqref{approx}.
For each $j$, take $h=h_j$ and let
$\zeta=\zeta_j=\|\sigma_T\|_{L^2(\nu_T)}+1/j$.
By \eqref{approx}, we have $\zeta_j\to0$ and
$B=\E{|\beta_T|^2}{T}+\zeta_j\to a(8t)$.
For simplicity, we omit the dependence of $\beta_s$,
$\sigma_s$, $w_s$ and $B$ on $j$.

Since $w_T=|\beta_T|^2+\zeta_j\geq\zeta_j$, we have
\[
 \E{\frac{H_T^2}{w_T}}{T}
 \leq\frac{T^2}{\zeta_j}\E{\sigma_T^2}{T}
 \leq T^2\zeta_j.
\]
It follows from \eqref{weighted} and \eqref{dissip} that
for any $s\in[t,2t]$,
\[
 s^2\E{\frac{\sigma_s^2}{w_s}}{s}
 \leq T^2\zeta_j+2\int_s^T u^2\E{|A_u|^2}{u}\,du
 \leq64t^2\zeta_j+16t\delta_t.
\]
Consequently, by \eqref{dissip}, we obtain
\begin{equation}\label{sigma}
 \E{\frac{\sigma_s^2}{w_s}}{s}
 \leq64\zeta_j+\frac{16\delta_t}{t},\qquad
 \int_t^{2t}\E{|A_s|^2}{s}\,ds\leq\frac{8\delta_t}{t}.
\end{equation}
Let $\gamma$ be a compactly supported smooth one-form on $M$.
Since $d\nu_s=e^{f+\ell_s}dV_g$, we have
\[
 \E{\nabla_i\gamma_j\nabla^j\gamma^i}{s}
 =\E{|\Div_{\nu_s}\gamma|^2
 -(\Ric-\nabla^2(f+\ell_s))(\gamma^\sharp,\gamma^\sharp)}{s}.
\]
Since $d\nu_s=e^{f+\ell_s}dV_g$ and
$\Ric-\nabla^2(f+\ell_s)=g/(2s)-A_s$, by the weighted
Weitzenb\"ock formula \cite[Lemma~2.1]{IRS}, for any
compactly supported smooth one-form $\gamma$ on $M$, we have
\begin{equation}\label{weitz}
 \E{|d\gamma|^2+|\Div_{\nu_s}\gamma|^2}{s}
 =\E{|\nabla\gamma|^2+\frac{1}{2s}|\gamma|^2
 -A_s(\gamma^\sharp,\gamma^\sharp)}{s}.
\end{equation}
Fix $\Lambda\geq1$ and let $\gamma_s=\xi_s\beta_s$, where
$\xi_s$ is defined in Lemma~\ref{cutoff}. Since
$d\beta_s=d\alpha$, we have
\[
 d\gamma_s=\xi_s d\alpha+d\xi_s\wedge\beta_s,\qquad
 \Div_{\nu_s}\gamma_s=\xi_s\sigma_s+
 \langle d\xi_s,\beta_s\rangle.
\]
By \eqref{alpha}, \eqref{tail} and $|d\xi_s\wedge\beta_s|^2+|\langle d\xi_s,\beta_s\rangle|^2
=|d\xi_s|^2|\beta_s|^2$, we obtain
\[
 |d\gamma_s|^2+|\Div_{\nu_s}\gamma_s|^2
 \leq4|\Ric|^2+\frac{\Lambda B}{2}\frac{\sigma_s^2}{w_s}
 +2|\beta_s|^2|d\xi_s|^2.
\]
Moreover, by the Cauchy--Schwarz inequality and \eqref{beta4},
\[
 \E{|A_s||\gamma_s|^2}{s}
 \leq\|A_s\|_{L^2(\nu_s)}\|\beta_s\|_{L^4(\nu_s)}^2
 \leq B\|A_s\|_{L^2(\nu_s)}.
\]

It follows from \eqref{ric}, \eqref{cut}, \eqref{sigma}
and \eqref{beta4} that
$d\gamma_s,\Div_{\nu_s}\gamma_s\in L^2(\nu_s)$ and
$|A_s||\gamma_s|^2\in L^1(\nu_s)$
for a.e.\ $s\in[t,2t]$.
Fix such an $s$. We choose $\chi_k\in C_c^\infty(M)$ such that $0\leq\chi_k\leq1$,
$\chi_k=1$ on $B_g(x,k)$,
$\operatorname{supp}\chi_k\subset B_g(x,2k)$ and
$|\nabla\chi_k|\leq C/k$.
By \eqref{weitz}, we obtain
\[
 \frac{1}{2s}\E{\chi_k^2|\gamma_s|^2}{s}
 \leq\E{|d(\chi_k\gamma_s)|^2+
 |\Div_{\nu_s}(\chi_k\gamma_s)|^2}{s}
 +\E{\chi_k^2|A_s||\gamma_s|^2}{s}.
\]
Since $|\nabla\chi_k|\leq C/k$ and
$\gamma_s\in L^2(\nu_s)$, we have
\[
 \E{|d\chi_k\wedge\gamma_s|^2+
 |\langle d\chi_k,\gamma_s\rangle|^2}{s}
 \leq\frac{C}{k^2}\E{|\gamma_s|^2}{s}\to0.
\]
Thus $d(\chi_k\gamma_s)\to d\gamma_s$ and
$\Div_{\nu_s}(\chi_k\gamma_s)\to\Div_{\nu_s}\gamma_s$
in $L^2(\nu_s)$. Since $|A_s||\gamma_s|^2\in L^1(\nu_s)$,
letting $k\to\infty$ gives
\[
 \frac{1}{2s}\E{|\gamma_s|^2}{s}
 \leq\E{|d\gamma_s|^2+|\Div_{\nu_s}\gamma_s|^2}{s}
 +\E{|A_s||\gamma_s|^2}{s}.
\] Thus
\begin{equation}\label{weit}
 \frac{1}{2s}\E{\xi_s^2|\beta_s|^2}{s}
 \leq4Q(s)+\frac{\Lambda B}{2}\E{\frac{\sigma_s^2}{w_s}}{s}
 +2\E{|\beta_s|^2|d\xi_s|^2}{s}
 +B\|A_s\|_{L^2(\nu_s)}.
\end{equation}
By \eqref{sigma},
$\int_t^{2t}\|A_s\|_{L^2(\nu_s)}\,ds\leq\sqrt{8\delta_t}$.
Integrating \eqref{weit} over $[t,2t]$ and using
\eqref{ric}, \eqref{tail}, \eqref{cut} and \eqref{sigma},
we obtain
\begin{align*}
 \frac{\log2}{2}\left(a(t)-B\sqrt{\frac2\Lambda}\right)
 \leq2\big(U(t)-U(2t)\big)+B\left(32\Lambda t\zeta_j+8\Lambda\delta_t
 +\sqrt{\frac2\Lambda}+\sqrt{8\delta_t}\right).
\end{align*}
Letting $j\to\infty$ with $t$ and $\Lambda$ fixed and
using $\zeta_j\to0$ and $B\to a(8t)$, we obtain
\[
 a(t)\leq\frac4{\log2}\big(U(t)-U(2t)\big)
 +a(8t)\left(24\Lambda\delta_t
 +4\sqrt{\frac2\Lambda}+3\sqrt{8\delta_t}\right).
\]
If $0<\delta_t\leq1$, taking $\Lambda=\delta_t^{-2/3}$
and using $\delta_t^{1/2}\leq\delta_t^{1/3}$, we have
\[
 24\Lambda\delta_t+4\sqrt{\frac2\Lambda}
 +3\sqrt{8\delta_t}
 \leq(24+10\sqrt2)\delta_t^{1/3}
 \leq40\delta_t^{1/3}.
\]
If $\delta_t=0$, letting $\Lambda\to\infty$ gives
\eqref{con}. If $\delta_t>1$, \eqref{con} follows from
$a(t)\leq a(8t)$ and $U(t)\geq U(2t)$.
\end{proof}

\section{Volume control at a fixed point}\label{sec:fixed}

By Theorem~\ref{diss}, we have $S_x(T)\leq n\log T+C$
for any $x\in M$ and $T\geq1$. As a consequence of
Proposition~\ref{contract}, we obtain the following
improved estimate.

\begin{prop}\label{drop}
For any fixed $o\in M$, there exist a universal
constant $b>0$ and a constant $C_o>0$ such that
\begin{equation}\label{loss}
 S_o(T)\leq C_o+(n-b)\log T,\qquad T\geq1.
\end{equation}
\end{prop}

\begin{proof}
By \eqref{eq:fisher-bound}, we have $0\leq U_o(t)\leq n/t$.
Since $a_o(t)$ is nondecreasing and bounded above by $1$,
it follows from \eqref{mono} that
$a_\infty:=\lim_{t\to\infty}a_o(t)\geq R(o)>0$.

We claim that there exists $T_0\geq1$ such that
\begin{equation}\label{eq:entropy-drop}
 \N_o(T)-\N_o(2T)\geq80^{-3}
\end{equation}
for any $T\geq T_0$. Otherwise, there exists a sequence
$t_j\to\infty$ such that
$\N_o(8t_j)-\N_o(16t_j)<80^{-3}$.
By \eqref{con}, we have
\[
 a_o(t_j)\leq\frac12a_o(8t_j)
 +\frac4{\log2}\big(U_o(t_j)-U_o(2t_j)\big).
\]
Letting $j\to\infty$, we obtain
$a_\infty\leq a_\infty/2$ which is a contradiction.

For any $T\geq T_0$, choose an integer $k\geq0$ such that
$2^kT_0\leq T<2^{k+1}T_0$. By \eqref{eq:entropy-drop}, we obtain
\[
 \N_o(T)\leq\N_o(2^kT_0)
 \leq\N_o(T_0)-k80^{-3}
 \leq C_o-\frac{80^{-3}}{\log2}\log T.
\]
Then we obtain $S_o(T)\leq C_o+(n-b)\log T$ for $T\geq T_0$,
where $b=80^{-3}/\log 2$. Thus \eqref{loss} holds for all
$T\geq1$ by choosing $C_o$ sufficiently large.
\end{proof}

Proposition \ref{drop} gives an upper bound for the volume growth. We will also need to give a volume growth lower bound to get a contradiction. We first give the following Lemma.

\begin{lemma}\label{point}
Let $A>0$ and $l>0$. There exists $C=C(n,A,l)$ such that if
$\N_x(v)\ge-A$ for some $v>0$, then for all $0<s\le v/16$,
\begin{equation}\label{power}
 R(x)\le C P_sR(x)+C(s/v)^l .
\end{equation}
\end{lemma}
\begin{proof}
Let $s_i=8^i s$ and $k$ be the largest integer with $16s_k\le v$.
Define $q_i=\min\{1,40\delta_{s_i}^{1/3}\}$. By \eqref{con} and
monotonicity of $a_x$,
\[
 a_x(s_i)\le q_i a_x(s_{i+1})+\frac4{\log2}
                      \big(U_x(s_i)-U_x(2s_i)\big).
\]
As $a_x\le1$, $q_i\le1$ and $U_x$ is nonincreasing, we have
\[
 a_x(s)\le\prod_{i=0}^k q_i+\frac4{\log2}U_x(s).
\]
The intervals $[8s_i,16s_i]$, $0\leq i\leq k$,
are pairwise disjoint and contained in $(0,v]$. By
Theorem~\ref{diss}, we have
\[
 \sum_{i=0}^k\delta_{s_i}
 \leq\N_x(8s)-\N_x(v)\leq C_n+A.
\]
By the arithmetic-geometric mean inequality, we obtain
\[
 \prod_{i=0}^k q_i
 \leq40^{k+1}\left(\frac{\sum_{i=0}^k\delta_{s_i}}{k+1}
 \right)^{(k+1)/3}
 \leq\left(\frac{40^3(C_n+A)}{k+1}\right)^{(k+1)/3}.
\]
For any $l>0$, choose $k_0=k_0(n,A,l)$ sufficiently large
such that $40^3(C_n+A)/(k_0+1)\leq8^{-3l}$.
Then $\prod_{i=0}^k q_i\leq8^{-l(k+1)}$ for any $k\geq k_0$.
Since $q_i\leq1$, we conclude that
$\prod_{i=0}^k q_i\leq C(n,A,l)8^{-l(k+1)}$
for all $k\geq0$.
Thus
\[
 a_x(s)\leq C(n,A,l)\left(\frac{s}{v}\right)^l
 +\frac4{\log2}U_x(s).
\]
Combining this with \eqref{mono} and $U_x(s)=P_sR(x)$
yields \eqref{power}.
\end{proof}

By Lemma \ref{point} and the strongly $\kappa$-noncollapsing assumption, we have the following volume growth lower bound estimate .

\begin{lemma}\label{peak}
Suppose that $(M,g)$ is strongly $\kappa$-noncollapsed. Let $y\in M$ and $v\geq1$ satisfy
\begin{equation}\label{first}
 V_y(\sqrt{v/2})\geq\kappa(v/2)^n,\qquad
 V_y(\sqrt v)<\kappa v^n.
\end{equation}
Then for any $\epsilon\in(0,1)$, there exists a constant
$c=c(n,\kappa,\epsilon)>0$ such that
\begin{equation}\label{peakestimate}
 \Vol_g\{z\in B_g(y,2\sqrt v):R(z)\geq cv^{-1-\epsilon}\}
 \geq cv^{(1-\epsilon)n}.
\end{equation}
\end{lemma}

\begin{proof}
For any $z\in B_g(y,2\sqrt v)$, we have
$B_g(y,\sqrt{v/2})\subset B_g(z,3\sqrt v)$.
By \eqref{vol} and \eqref{first}, we obtain
\[
 S_z(v)\geq\log V_z(3\sqrt v)-\frac94
 \geq\log\kappa+n\log(v/2)-\frac94.
\]
It follows from the definition of $\N_z$ that
$$\N_z(v)\geq\log\kappa-n\log(8\pi e)-9/4.$$
Thus there exists a constant $A=A(n,\kappa)>0$ such that
$\N_z(v)\geq-A$ for all $z\in B_g(y,2\sqrt v)$.

By taking $l=1/\epsilon$ in Lemma~\ref{point}, we have
\[
 R(z)\leq CP_sR(z)+C(s/v)^l
\]
for any $z\in B_g(y,2\sqrt v)$ and $0<s\leq v/16$,
where $C=C(n,\kappa,\epsilon)>0$.
Choose $c_0\in(0,1/16)$ such that $Cc_0^l\leq1/2$ and
let $s=c_0v^{1-\epsilon}$. Then $C(s/v)^l\leq1/(2v)$.
Consequently,
\[
 R(z)\leq CP_sR(z)+\frac{1}{2v}
\]
for any $z\in B_g(y,2\sqrt v)$.

By \eqref{nc} and the second inequality in \eqref{first},
there exists $z_0\in B_g(y,\sqrt v)$ such that $R(z_0)>1/v$.
Thus $P_sR(z_0)\geq1/(2Cv)$. On the other hand, by
\eqref{eq:fisher-bound}, we have $P_sR(z)\leq n/s$.
Hence
\begin{equation}\label{peaklocal}
 P_sR(z_0)\geq\frac{1}{2Cv},\qquad
 \sup_{B_g(y,2\sqrt v)}R\leq\frac{C_1}{s},
\end{equation}
where $C_1=nC+1$.

Let $r=\sqrt{s/C_1}$. Since $r\leq\sqrt v$, we have
$B_g(z_0,r)\subset B_g(y,2\sqrt v)$.
By \eqref{peaklocal}, $\sup_{B_g(z_0,r)}R\leq r^{-2}$.
It follows from the strong $\kappa$-noncollapsing condition
that
\[
 V_{z_0}(r)\geq\kappa r^{2n}
 =\kappa(c_0/C_1)^n v^{(1-\epsilon)n}.
\]

Finally, let $p=1+\epsilon$. Since $0\leq R\leq1$,
by \eqref{ric} we have $R(z)\geq P_sR(z)\geq P_s(R^p)(z)$.
For any $z\in B_g(z_0,r)$, applying \eqref{ph} to $R$
and using \eqref{peaklocal}, we obtain
\begin{align*}
 R(z)&\geq\big(P_sR(z_0)\big)^p
 \exp\left(-\frac{p\,d_g^2(z,z_0)}{4(p-1)s}\right)\\
 &\geq(2C)^{-p}\exp\left(-\frac{p}{4(p-1)}\right)
 v^{-1-\epsilon}.
\end{align*}
Combining this with the volume lower bound for $B_g(z_0,r)$,
we obtain \eqref{peakestimate} by choosing $c$ sufficiently
small.
\end{proof}
\section{Comparison at moving centers}\label{sec:end}
Fix $o\in M$. Throughout this section, we write
$d\nu_T=u(T,o,\cdot)d\mu=q_T\,dV_g$.
By Corollary~\ref{volume growth}, for any $z\in M$ and $v>0$,
we have
\begin{equation}\label{upper}
 V_z(2\sqrt v)\le C_n v^n.
\end{equation}

\begin{lemma}\label{compare}
For any $T,v>0$, let $b_v=P_v\sqrt{q_{T+v}}$ and
$G_v=P_v(|\nabla\sqrt{q_{T+v}}|^2)$. Then
\begin{equation}\label{l2}
 \int_M|b_v-\sqrt{q_T}|^2\,dV_g\leq\frac{nv}{T},\qquad
 \int_M G_v\,dV_g\leq\frac{n}{4(T+v)}.
\end{equation}
Moreover, $b_v\in C^1(M)$. For a.e. $y\in M$ and every $z\in M$, we have
\begin{equation}\label{gr}
 |\nabla b_v|^2(z)\leq
 \exp\left(\frac{d_g^2(y,z)}{2v}\right)G_v(y).
\end{equation}
\end{lemma}

\begin{proof}
For any nonnegative measurable function $h$ on $M$, we have
\[
 \int_M P_vh\,d\nu_T=P_T(P_vh)(o)
 =P_{T+v}h(o)=\int_M h\,d\nu_{T+v}.
\]
By \eqref{mass},
\[
 \int_M b_v^2\,dV_g
 \leq\int_M P_vq_{T+v}\,dV_g
 \leq\int_M q_{T+v}\,dV_g=1.
\]

Then we have $\log q_t\in L^1(\nu_t)$ for any $t>0$ by the proof of Theorem~\ref{diss}. By Jensen's inequality, $P_v(\log q_{T+v})\leq2\log b_v$.
Since $\log r\leq r-1$ for any $r>0$, we obtain
\[
 2\left(1-\frac{b_v(y)}{\sqrt{q_T(y)}}\right)
 \leq\log\frac{q_T(y)}{b_v^2(y)}
 \leq\log q_T(y)-P_v(\log q_{T+v})(y)
\]
for a.e. $y\in M$. Integrating with respect to $\nu_T$
and using \eqref{fisher} and \eqref{eq:fisher-bound}, we have
\begin{align*}
 \int_M|b_v-\sqrt{q_T}|^2\,dV_g
 &\leq2-2\int_M b_v\sqrt{q_T}\,dV_g\\
 &\leq S_o(T+v)-S_o(T)\\
 &=\int_T^{T+v}I_o(s)\,ds
 \leq n\log\left(1+\frac vT\right)
 \leq\frac{nv}{T}.
\end{align*}
On the other hand, by \eqref{mass} and \eqref{eq:fisher-bound},
\[
 \int_M G_v\,dV_g
 \leq\int_M|\nabla\sqrt{q_{T+v}}|^2\,dV_g
 \leq\frac14 I_o(T+v)\leq\frac{n}{4(T+v)}.
\]
For any $\varphi\in C_c^\infty(M)$,
by \eqref{ph} with $p=2$,
we have
\begin{equation}\label{eq:compare-gradient}
 |\nabla P_v\varphi|^2(z)
 \leq\big(P_v|\nabla\varphi|(z)\big)^2
 \leq\exp\left(\frac{d_g^2(y,z)}{2v}\right)
 P_v(|\nabla\varphi|^2)(y).
\end{equation}

Let $h=\sqrt{q_{T+v}}$ and $h_j=\chi_jh$, where
$\chi_j\in C_c^\infty(M)$ satisfies $0\leq\chi_j\leq1$,
$\chi_j=1$ on $B_g(o,j)$, $\operatorname{supp}\chi_j
\subset B_g(o,2j)$ and $|\nabla\chi_j|\leq C/j$.
By \eqref{mass} and \eqref{l2},
$P_v(h^2+|\nabla h|^2)(y)<\infty$ for a.e. $y\in M$.
Hence, by the dominated convergence theorem, for a.e. $y\in M$,
we have
\[
 P_v\big(|h_j-h|^2+|\nabla h_j-\nabla h|^2\big)(y)\to0.
\]
Applying \eqref{ph} with $p=2$ to $|h_j-h|$, we obtain
\[
 |P_vh_j(z)-b_v(z)|^2
 \leq\exp\left(\frac{d_g^2(y,z)}{2v}\right)
 P_v(|h_j-h|^2)(y).
\]
Thus $P_vh_j\to b_v$ uniformly on compact subsets of $M$.
Applying \eqref{eq:compare-gradient} to $h_j-h_k$, we
conclude that $\nabla P_vh_j$ is uniformly Cauchy on
compact subsets of $M$. Hence $b_v\in C^1(M)$ and
$P_vh_j\to b_v$ in $C^1_{\mathrm{loc}}(M)$.
Finally, taking $\varphi=h_j$ in \eqref{eq:compare-gradient}
and letting $j\to\infty$, we obtain \eqref{gr}.
\end{proof}

\subsection*{Volume at the first failing scale}
For any $v\geq2$, let $D_v$ be the set of points $y\in M$
satisfying \eqref{first}, namely,
\[
 D_v=\left\{y\in M: V_y(\sqrt{v/2})\geq\kappa(v/2)^n,
 \quad V_y(\sqrt v)<\kappa v^n\right\}.
\]
Since $V_y(r)=\int_M\mathbf{1}_{\{d_g(y,z)<r\}}\,dV_g(z)$
is measurable in $y$ for any fixed $r>0$ by Tonelli's theorem,
$D_v$ is measurable. We have the following estimate for the measure of $D_v$.
\begin{lemma}\label{choice}
Suppose that $(M,g)$ is strongly $\kappa$-noncollapsed
on all scales. For any $0<\epsilon<1$, let
$\gamma=1+(n+1)\epsilon$. Then for any $T>0$ and
$v\geq2$, we have
\begin{equation}\label{exception}
 \nu_T(D_v)\le C(n,\kappa,\epsilon)\,\frac{v^\gamma}{T}.
\end{equation}
\end{lemma}

\begin{proof}
Let $B_v(y)=B(y,2\sqrt v)$ and $E_v=|b_v-\sqrt{q_T}|^2$.
Integrating \eqref{gr} on a minimizing geodesic from $y$ to $z$
gives for almost every $y$ and all $z\in B_v(y)$,
\[
 |b_v(y)-b_v(z)|\le 2e\sqrt{vG_v(y)}.
\]
Insert $b_v(y)$, $b_v(z)$ and $\sqrt{q_T(z)}$ into the expression for
$\sqrt{q_T(y)}$ and square. Then we have
\begin{equation}\label{chain}
 q_T(y)\le C\big(E_v(y)+vG_v(y)+E_v(z)+q_T(z)\big).
\end{equation}
For $y\in D_v$, by Lemma~\ref{peak},
\[
 Z_y=\{z\in B_v(y):R(z)\ge c\,v^{-1-\epsilon}\},\qquad
 \Vol Z_y\ge c\,v^{(1-\epsilon)n}.
\]
Since $R(z)\geq cv^{-1-\epsilon}$ for any $z\in Z_y$,
we have $q_T(z)\leq c^{-1}v^{1+\epsilon}R(z)q_T(z)$.
Integrating \eqref{chain} over $Z_y$ and using
$Z_y\subset B_v(y)$ and $\Vol_g(Z_y)\geq cv^{(1-\epsilon)n}$,
we obtain
\[
 q_T(y)\leq C(E_v(y)+vG_v(y))+Cv^{-(1-\epsilon)n}\int_{B_v(y)}(E_v+v^{1+\epsilon}Rq_T)\,dV_g
\]
for a.e.\ $y\in D_v$.
Let $F$ be a nonnegative measurable function on $M$.
By Tonelli's theorem and \eqref{upper}, we have
\[
 \int_{D_v}\!\left(\int_{B_v(y)}F(z)\,dV_g(z)\right)dV_g(y)
 \le \int_M V_z(2\sqrt v) F(z)\,dV_g(z)
 \le C_n v^n\int_M F\dV .
\]
Since $\int_M Rq_T\dV=U_o(T)\le n/T$, it follows from
\eqref{l2} that
\[
 \nu_T(D_v)\le C\left(\frac vT+
          v^{n\epsilon}\frac{v+v^{1+\epsilon}}{T}\right)
 \le C\,\frac{v^\gamma}{T},
\]
where $C$ depends only on $n,\kappa,\epsilon$.
\end{proof}

Now, we are ready to prove Theorem \ref{thm}.

\begin{proof}[Proof of Theorem~\ref{thm}]
Suppose by contradiction that $\Ric\not\equiv0$.
Let $b>0$ be the constant given by Proposition~\ref{drop}.

For any $T\geq1$, by the proof of Theorem~\ref{diss},
we have $\log q_{2T}\in L^1(\nu_{2T})$. Hence
\[
 \int_M P_T(|\log q_{2T}|)\,d\nu_T
 =\int_M|\log q_{2T}|\,d\nu_{2T}<\infty.
\]
Moreover, by \eqref{mass}, $\int_M P_Tq_{2T}\,dV_g\leq1$.
Thus, applying \eqref{logh} to $q_{2T}$, we obtain
\[
 P_T(\log q_{2T})(y)\leq\log P_Tq_{2T}(z)+\frac14
\]
for a.e. $y\in M$ and a.e. $z\in B_g(y,\sqrt T)$.
Thus,
\[
 V_y(\sqrt T)\exp\left(P_T(\log q_{2T})(y)-\frac14\right)
 \leq\int_M P_Tq_{2T}\,dV_g\leq1.
\]
Consequently, $\log V_y(\sqrt T)\leq1/4-P_T(\log q_{2T})(y)$
for a.e. $y\in M$.

Since $R\leq1$, it follows from \eqref{nc} that
$V_y(\sqrt T)\geq V_y(1)\geq\kappa$ for any $y\in M$.
Moreover, by the definition of $S_o$, we have
\[
 \int_M P_T(\log q_{2T})\,d\nu_T
 =\int_M\log q_{2T}\,d\nu_{2T}=-S_o(2T).
\]
Thus, integrating the upper bound for $\log V_y(\sqrt T)$
with respect to $\nu_T$ and applying Proposition~\ref{drop},
we obtain
\begin{equation}\label{meanvol}
 \int_M\log V_y(\sqrt T)\,d\nu_T(y)
 \leq S_o(2T)+\frac14\leq C_o+(n-b)\log T.
\end{equation}

We next derive a lower bound for the integral in
\eqref{meanvol}. Choose $\delta\in(0,\min\{1,b/n\})$
and choose $\epsilon\in(0,1)$ sufficiently small
such that $(1-\delta)\gamma<1$, where
$\gamma=1+(n+1)\epsilon$.
For sufficiently large $T$, let
$k=\lfloor(1-\delta)\log_2 T\rfloor$ and
$\mathcal B_T=\bigcup_{j=1}^k D_{2^j}$.
By Lemma~\ref{choice}, we have
\begin{equation}\label{probability}
 p_T:=\nu_T(\mathcal B_T)
 \leq\frac{C}{T}\sum_{j=1}^k2^{j\gamma}
 \leq CT^{(1-\delta)\gamma-1}\to0
\end{equation}
as $T\to\infty$.

For any $y\in M\setminus\mathcal B_T$, we claim that
\[
 V_y(2^{j/2})\geq\kappa\,2^{jn},\qquad 0\leq j\leq k.
\]
Indeed, the assertion holds for $j=0$ since
$V_y(1)\geq\kappa$. Suppose that it holds for $j-1$
with $1\leq j\leq k$. Since $y\notin D_{2^j}$, we have
$V_y(2^{j/2})\geq\kappa\,2^{jn}$.
This proves the claim by induction.

By the choice of $k$, we have
$T^{1-\delta}/2<2^k\leq T^{1-\delta}\leq T$.
It follows that
\[
 V_y(\sqrt T)\geq V_y(2^{k/2})
 \geq\kappa\,2^{-n}T^{(1-\delta)n}
\]
for any $y\in M\setminus\mathcal B_T$.
Combining this with $V_y(\sqrt T)\geq\kappa$ for
$y\in\mathcal B_T$ and \eqref{meanvol}, we obtain
\[
 \log\kappa+(1-p_T)n\log\frac{T^{1-\delta}}{2}
 \leq\int_M\log V_y(\sqrt T)\,d\nu_T(y)
 \leq C_o+(n-b)\log T.
\]
Letting $T\to\infty$, we obtain
$n(1-\delta)\leq n-b$, which
contradicts $\delta<b/n$. Hence $\Ric\equiv0$.
\end{proof}

\section{Ordinary noncollapsing in complex dimension two}\label{sec:surface}

In this section, we prove Theorem~\ref{surface}.
Suppose that $(M,g)$ is $\kappa$-noncollapsed. We shall show that $(M,g)$ is strongly
$\kappa'$-noncollapsed for some
$\kappa'>0$, which contradicts Theorem~\ref{thm}. We assume $n=2$ throughout this section.

\subsection{An integral estimate and a line in the limit}
\begin{lemma}\label{smallaverage}
For any $A\geq1$, there exists a constant $C_A>0$ depending
only on $A$ such that
\begin{equation}\label{avR}
 \frac{1}{r^4}\int_{B_g(p,Ar)}R\,dV_g\leq C_A\sqrt{R(p)}
\end{equation}
for any $p\in M$ and $0<r\leq1$.
\end{lemma}

\begin{proof}
Let $t=r^2$ and $d\nu_{t,z}(y)=u(t,z,y)\,d\mu(y)$. By the definition of the heat semigroup, we have
\[
P_t\mathbf1_{M\setminus B_g(z,Dr)}(z)
=\int_{M\setminus B_g(z,Dr)}u(t,z,y)\,d\mu(y)
=\nu_{t,z}\bigl(M\setminus B_g(z,Dr)\bigr).
\]
Note that
\[
\mathbf1_{\{d_g(z,y)\geq Dr\}}
\leq\frac{d_g(z,y)^2}{D^2r^2}.
\]
By Chebyshev's inequality, we have
\[
\begin{aligned}
P_t\mathbf1_{M\setminus B_g(z,Dr)}(z)
&\leq
\frac1{D^2r^2}
\int_{M\setminus B_g(z,Dr)}
d_g(z,y)^2u(t,z,y)\,d\mu(y)\\
&\leq
\frac1{D^2r^2}
\int_Md_g(z,y)^2u(t,z,y)\,d\mu(y).
\end{aligned}
\]
By (\ref{moment}) and $t=r^2$, we obtain
\[
\begin{aligned}
P_t\mathbf1_{M\setminus B_g(z,Dr)}(z)
&\leq\frac{C(t+t^2)}{D^2r^2}
=\frac{C(r^2+r^4)}{D^2r^2}.
\end{aligned}
\]
Since $0<r\leq1$, we have $r^4\leq r^2$, and therefore
\[
P_t\mathbf1_{M\setminus B_g(z,Dr)}(z)\le\frac{C(r^2+r^4)}{D^2r^2}
\leq\frac{2Cr^2}{D^2r^2}
=\frac{2C}{D^2}.
\]
By taking $D$ sufficiently large,  Lemma~\ref{lem:heat-moment} implies
$$P_t\mathbf{1}_{B_g(z,Dr)}(z)\geq(1-\frac{2C}{D^2})\ge1/2$$
for any $z\in M$.

Let $B=B_g(p,Ar)$ and $B'=B_g(p,(A+D)r)$.
Since $B_g(z,Dr)\subset B'$ for any $z\in B$, we have
$P_t\mathbf{1}_{B'}(z)\geq1/2$ on $B$.
By the symmetry of the heat kernel, we obtain
\[
 \frac12\int_B R\,d\mu
 \leq\int_M R\,P_t\mathbf{1}_{B'}\,d\mu
 =\int_{B'}P_tR\,d\mu.
\]
For any $y\in B'$, applying \eqref{ph} to $R$ with
exponent $2$, we have
\[
 (P_tR(y))^2\leq e^{(A+D)^2/2}P_t(R^2)(p)
 \leq e^{(A+D)^2/2}P_tR(p)
 \leq e^{(A+D)^2/2}R(p).
\]
Then we obtain
\[
 \int_B R\,dV_g\leq2e^{2(A+D)}\int_{B'}P_tR\,dV_g
 \leq C_A\sqrt{R(p)}V_p((A+D)r)\leq C_A \sqrt{R(p)}r^4.
\]
\end{proof}

By a similar conformal method in \cite{LLW21}, we have the following lemma.

\begin{lemma}\label{blowline}
Let $p_i\in M$ and $r_i>0$ be sequences satisfying
\[
 R(p_i)\to0,\qquad r_i\to0,\qquad
 V_{p_i}(r_i)\geq vr_i^4
\]
for some constant $v>0$. Let $g_i=r_i^{-2}g$, $u_i=\frac{f-f(p_i)}{r_i}$, $\widehat g_i=e^{r_i u_i}g_i$.
Then, after passing to a subsequence, $(M,g_i,p_i)$ and
$(M,\widehat g_i,p_i)$ converge to the same pointed metric
space $(X,d,p_\infty)$ in the pointed Gromov--Hausdorff sense.
Moreover, $(X,d)$ splits isometrically as $\mathbb R\times Y$
for some complete length space $Y$.
\end{lemma}

\begin{proof}
Let $w_i=r_iu_i=f-f(p_i)$. By the conformal
change formulas in real dimension four, we obtain
\begin{equation}\label{scaleconf}
 \Ric_{\widehat g_i}
 =\frac{r_i^2}{2}\left(du_i\otimes du_i
 -e^{-r_i u_i}\widehat g_i\right),\qquad
 \Delta_{\widehat g_i}u_i=r_ie^{-r_i u_i}.
\end{equation}
Let $L_i=r_i^{-1/2}$. We have $|r_iu_i|\leq4\sqrt{r_i}$
on $B_{g_i}(p_i,4L_i)$. Consequently,
\[
 e^{-4\sqrt{r_i}}g_i\leq\widehat g_i
 \leq e^{4\sqrt{r_i}}g_i
 \quad\text{on }B_{g_i}(p_i,4L_i).
\]
In particular, we have $|\Ric_{\widehat g_i}|_{\widehat g_i}\leq Cr_i^2
 \quad\text{on }B_{\widehat g_i}(p_i,2L_i)$.

For any $x,y\in B_{g_i}(p_i,L_i)$, a minimizing
$g_i$-geodesic joining $x$ and $y$ is contained in
$B_{g_i}(p_i,4L_i)$. On the other hand, any curve joining
$x$ and $y$ which leaves $B_{g_i}(p_i,4L_i)$ has
$\widehat g_i$-length at least $3e^{-2\sqrt{r_i}}L_i$.
It follows that
\[
 e^{-2\sqrt{r_i}}d_{g_i}(x,y)\leq
 d_{\widehat g_i}(x,y)\leq e^{2\sqrt{r_i}}d_{g_i}(x,y).
\]
After passing to a subsequence, $(M,g_i,p_i)$ converges to a complete length
space $(X,d,p_\infty)$ in the pointed Gromov--Hausdorff sense.
Since $L_i\to\infty$ and $r_i\to0$, $(M,\widehat g_i,p_i)$ converges
to the same pointed limit.

We next show that $(X,d)$ contains a line.
Let $\Phi_s^i$ be the one-parameter family of diffeomorphisms
generated by $\nabla^{g_i}u_i$. Since $(M,g_i)$ is complete
and $|\nabla^{g_i}u_i|_{g_i}\leq1$, $\Phi_s^i$ is defined
for all $s\in\mathbb R$. Then we have
\[
 \frac{d}{ds}\log\operatorname{Jac}_{g_i}\Phi_s^i(x)
 =\Delta_{g_i}u_i(\Phi_s^i(x))=r_iR(\Phi_s^i(x)).
\]
It follows that
$e^{-r_i|s|}\leq\operatorname{Jac}_{g_i}\Phi_s^i
\leq e^{r_i|s|}$.

For any fixed $A\geq1$ and $|s|\leq A$, we have
$\Phi_s^i(B_{g_i}(p_i,1))\subset B_{g_i}(p_i,A+1)$.
By a change of variables and Lemma~\ref{smallaverage},
\begin{align}
 &\int_{B_{g_i}(p_i,1)}\int_{-A}^{A}
 R(\Phi_s^i(x))\,ds\,dV_{g_i}(x)\notag\\
 &\leq2Ae^{Ar_i}\int_{B_{g_i}(p_i,A+1)}R\,dV_{g_i}\notag\\
 &=2Ae^{Ar_i}r_i^{-4}
 \int_{B_g(p_i,(A+1)r_i)}R\,dV_g
 \leq C_A\sqrt{R(p_i)}\to0.
 \label{flowav}
\end{align}

Applying \eqref{flowav} successively with $A=1,2,\ldots$
and passing to a diagonal subsequence, which we still
denote by $i$, we obtain
\[
 \int_{B_{g_i}(p_i,1)}\int_{-i}^{i}
 R(\Phi_s^i(x))\,ds\,dV_{g_i}(x)\leq\frac vi.
\]
Since $\Vol_{g_i}(B_{g_i}(p_i,1))\geq v$, there exists $x_i\in B_{g_i}(p_i,1)$ such that
$\int_{-i}^{i}R(\Phi_s^i(x_i))\,ds\leq1/i$.

Let $\gamma_i(s)=\Phi_s^i(x_i)$. We have $\frac{d}{ds}u_i(\gamma_i(s))
 =|\nabla^{g_i}u_i|_{g_i}^2(\gamma_i(s))
 =1-R(\gamma_i(s))$.
Then we obtain
\begin{align*}
 b-a-\frac1i
 \leq u_i(\gamma_i(b))-u_i(\gamma_i(a))
 \leq d_{g_i}(\gamma_i(a),\gamma_i(b))\leq b-a.
\end{align*}
By the Arzel\`a--Ascoli theorem and a diagonal argument, after passing to a
subsequence, $\gamma_i$ converges locally uniformly to
a curve $\gamma_\infty:\mathbb R\to X$ in the pointed
Gromov--Hausdorff sense. Passing to the limit, we obtain
\[
 d(\gamma_\infty(a),\gamma_\infty(b))=|a-b|,
 \qquad a,b\in\mathbb R.
\]
Thus $\gamma_\infty$ is a line in $X$.
By the Cheeger--Colding splitting theorem
\cite[Theorem~6.64]{CC}, $(X,d)$ splits isometrically
as $\mathbb R\times Y$.
\end{proof}

\subsection{Curvature at points of small scalar curvature}

By the conformal method, we also have the following curvature estimate.
\begin{lemma}\label{surfreg}
For any $v>0$, there exist constants $\eta>0$,
$r_0\in(0,1]$ and $c>0$ depending only on $v$ such that
if $p\in M$ and $0<r\leq r_0$ satisfy
$R(p)\leq\eta$ and $V_p(r)\geq vr^4$, then
\begin{equation}\label{halfscale}
 r^2\sup_{B_g(p,r)}|\Rm_g|\leq\frac12.
\end{equation}
Moreover, there exists a diffeomorphism
$\Psi:B_{\mathbb R^4}(0,2c)\to U$ onto an open
neighborhood $U$ of $p$ with $\Psi(0)=p$ such that
$G=\Psi^*(r^{-2}g)$ is uniformly equivalent to the
Euclidean metric and
\begin{align}
  \|G\|_{C^k}+\|G^{-1}\|_{C^k}
 +\left\|\frac{f\circ\Psi-f(p)}{r}\right\|_{C^k}
 \leq C_k  \label{desired estimate}
\end{align}
on $B_{\mathbb R^4}(0,c)$ for any integer $k\geq0$,
where $C_k$ depends only on $v$ and $k$.
\end{lemma}

\begin{proof}
Fix $v>0$. For any $p\in M$ and $0<r\leq1$, let
$g_r=r^{-2}g$, $u_r=(f-f(p))/r$ and
$\widehat g_r=e^{ru_r}g_r$.
Let $r_h(q,\widehat g_r)$ denote the harmonic radius of
$\widehat g_r$ at $q$. We first claim that for sufficiently
small $\eta$ and $r_0$ depending only on $v$, we have
\begin{equation}\label{harmonicradius}
 r_h(q,\widehat g_r)\geq\rho(v)>0
 \quad\text{for all }q\in B_{g_r}(p,1).
\end{equation}
Otherwise, taking $\eta=r_0=\rho=1/i$, we obtain
a sequence as in Lemma~\ref{blowline} and points
$x_i\in B_{g_i}(p_i,1)$ such that
$r_h(x_i,\widehat g_i)<1/i$.

By Lemma~\ref{blowline},  $(M,\widehat g_i,p_i)$
subconverges to $(\mathbb R\times Y,(0,y_\infty))$ in the pointed
Gromov--Hausdorff sense. Moreover, by \eqref{scaleconf},
$|\Ric_{\widehat g_i}|_{\widehat g_i}\leq Cr_i^2$
on $B_{\widehat g_i}(p_i,8)$ for all sufficiently large $i$.
Then we have
$B_{g_i}(p_i,1)\subset B_{\widehat g_i}(p_i,2)$ and
\[
 \Vol_{\widehat g_i}B_{\widehat g_i}(p_i,2)
 \geq e^{-2r_i}\Vol_{g_i}B_{g_i}(p_i,1)
 \geq e^{-2r_i}v>\frac v2
\]
for all sufficiently large $i$.
Applying \cite[Theorem~2.7]{NZ} to
$(M,\frac14\widehat g_i,p_i)$ with volume lower bound
$v/32$, we obtain
\[
 \inf_{q\in B_{\widehat g_i}(p_i,2)}
 r_h(q,\widehat g_i)\geq\rho(v)>0,
\]
which is a contradiction. Thus \eqref{harmonicradius}
holds.

For any $q\in B_{g_r}(p,1)$, there exist harmonic coordinates of $\widehat g_r$
centered at $q$ in which the metric coefficients are
uniformly elliptic and have uniform $C^1$ bounds.
By decreasing $\rho$ if necessary, the coordinate
neighborhood is contained in $B_{g_r}(p,2)$ and its
coordinate image contains $B_{\mathbb R^4}(0,2c)$
for some $c=c(v)>0$.
Since $|u_r|\leq2$ and $|du_r|_{g_r}\leq1$ on
$B_{g_r}(p,2)$, it follows from \eqref{scaleconf} that
in harmonic coordinates, 
\begin{align} 
\widehat g_r^{ab}\partial_a\partial_b u_r
 =re^{-ru_r}.\label{eq:potential-equation}
 \end{align}
Moreover, the metric coefficients satisfy
\begin{align}
 \widehat g_r^{ab}\partial_a\partial_b
 (\widehat g_r)_{kl}
 =-2(\Ric_{\widehat g_r})_{kl}
 +Q_{kl}(\widehat g_r^{-1},\partial\widehat g_r),\label{eq:metric-equation}
\end{align}
where $Q_{kl}$ is quadratic in the first derivatives
of $\widehat g_r$.

We prove \eqref{desired estimate} by the following two steps. For convenience, we forget the subscript $r$ for $u_r$, $g_r$ and $\hat{g}_r$ in \textbf{Step 1} and \textbf{Step 2}.

\noindent\textbf{Step 1: Interior $C^{2,\alpha}$ estimates.}
 Since $|u|\leq2$ and $|r|\leq1$, we have$|re^{-ru}|\leq e^2.$
Thus the right-hand side of \eqref{eq:potential-equation} is uniformly bounded in $L^\infty$. By \eqref{scaleconf}, $\Ric_{\widehat g}$ depends only on $du$ and $\widehat g$. In particular, it does not contain second derivatives of $\widehat g$.  $Q_{kl}$ in \eqref{eq:metric-equation} is only controlled by the $C^1$ bounds of the harmonic coordinates. We choose a fixed cut-off function
\[
\chi\in C_c^\infty(B(0,2c)),\qquad
\chi=1\quad\text{on }B(0,3c/2).
\]
Applying interior $W^{2,p}$ estimates to $\chi u$ and $\chi\widehat g_{kl}$, for any $p>4$, we get
\[
\begin{aligned}
\|\chi u\|_{W^{2,p}(B(0,2c))}
\leq{}&C\Bigl(
\|re^{-ru}\|_{L^p(B(0,2c))}
+\|u\|_{W^{1,p}(B(0,2c))}
\Bigr).
\end{aligned}
\]
\[
\begin{aligned}
\|\chi\widehat g_{kl}\|_{W^{2,p}(B(0,2c))}
\leq{}&C\Bigl(
\|\Ric_{\widehat g}\|_{L^p(B(0,2c))}
+\|Q_{kl}\|_{L^p(B(0,2c))}+\|\widehat g_{kl}\|_{W^{1,p}(B(0,2c))}
\Bigr),
\end{aligned}
\]
The right-hand sides are both uniformly bounded. Hence,
\[
u_r,\widehat g_{kl}\in W^{2,p}(B(0,3c/2))
\]
with uniform $W^{2,p}$ bounds. Note $p>4$. For $\alpha=1-4/p$, the Sobolev embedding implies
\begin{equation}
\|u\|_{C^{1,\alpha}(B(0,3c/2))}
+\|\widehat g\|_{C^{1,\alpha}(B(0,3c/2))}
\leq C.
\label{eq:c1alpha}
\end{equation}

By \eqref{eq:c1alpha}, the coefficients $\widehat g^{ab}$ and the right-hand sides of \eqref{eq:potential-equation} and \eqref{eq:metric-equation} have uniform $C^{0,\alpha}$ bounds.  Therefore,   
$\Ric_{\widehat g}\in C^{0,\alpha}$ follows from \eqref{scaleconf}.
By \eqref{eq:metric-equation}, the quadratic terms $Q_{kl}$ also belong to $C^{0,\alpha}$. By interior Schauder estimates, we have 
\[
\|u\|_{C^{2,\alpha}}
+\|\widehat g\|_{C^{2,\alpha}}
\leq C
\]
on a slightly smaller ball.

\medskip
\noindent\textbf{Step 2: Bootstrapping to all orders.}
We prove by induction on $m$. Suppose  $u,\widehat g\in C^{m,\alpha}$
with uniform bounds for some $m\geq1$. Then, $du\in C^{m-1,\alpha}$.
By \eqref{scaleconf}, we have $\Ric_{\widehat g}\in C^{m-1,\alpha}$.
Moreover,
\[
Q_{kl}\in C^{m-1,\alpha},
\qquad re^{-ru}\in C^{m,\alpha}.
\]
By \eqref{eq:potential-equation}, \eqref{eq:metric-equation} and the Schauder estimates,  we get
\[
u,\widehat g\in C^{m+1,\alpha}
\]
with uniform bounds. With the estimate in \textbf{Step 1} and the induction argument. we obtain, for every $k\geq0$,
\[
\|u\|_{C^k(B(0,c))}
+\|\widehat g\|_{C^k(B(0,c))}
\leq C_k,
\]
where $C_k$ depends on $k$ and on the uniform constants in the initial estimates.

Finally, $g_r=e^{-ru}\widehat g$ and its inverse have the same $C^k$ bounds. Indeed, $u$ and all its derivatives are bounded, while $\widehat g$ is uniformly elliptic. The product rule therefore implies
\[
\|g_r\|_{C^k(B(0,c))}
+\|g_r^{-1}\|_{C^k(B(0,c))}
\leq C_k.
\]
It is equvalent to the desired estimete \eqref{desired estimate}.

It remains to prove \eqref{halfscale} after decreasing
$\eta$ and $r_0$ if necessary. Suppose otherwise.
Then there exist sequences $p_i\in M$, $r_i\to0$
and $q_i\in B_{g_i}(p_i,1)$ such that
$R(p_i)\to0$, $V_{p_i}(r_i)\geq vr_i^4$ and
\begin{equation}\label{curvcontradiction}
 |\Rm_{g_i}|(q_i)>\frac12.
\end{equation}
After passing
to a subsequence, $(g_i,u_i)$ converges smoothly in
the harmonic coordinates centered at $q_i$ to
$(g_\infty,u_\infty)$ on compact subsets of
$B_{\mathbb R^4}(0,c)$.
Since $r_i\to0$ and $\widehat g_i=e^{r_i u_i}g_i$,
it follows from \eqref{scaleconf} that
$\Ric_{g_\infty}=0$ and $\Delta_{g_\infty}u_\infty=0$.

On the other hand, by \eqref{avR},
we have
\[
 0\leq\int_{B_{g_i}(p_i,2)}
 (1-|du_i|_{g_i}^2)\,dV_{g_i}
 =r_i^{-4}\int_{B_g(p_i,2r_i)}R\,dV_g
 \leq C\sqrt{R(p_i)}\to0.
\]
Since the coordinate neighborhoods are contained in
$B_{g_i}(p_i,2)$ and $1-|du_i|_{g_i}^2\geq0$,
the smooth convergence implies that
$|du_\infty|_{g_\infty}^2=1$ on
$B_{\mathbb R^4}(0,c)$.
By the Bochner formula, we have
$\nabla^2_{g_\infty}u_\infty=0$.
Hence $g_\infty$ splits locally as the product of
a line and a three-dimensional Ricci-flat manifold.
Since every three-dimensional Ricci-flat manifold
is flat, $g_\infty$ is flat. Consequently,
\[
 |\Rm_{g_i}|(q_i)\to|\Rm_{g_\infty}|(0)=0,
\]
which contradicts \eqref{curvcontradiction}.
\end{proof}

At points with small scalar curvature, the full curvature can be controlled by the scalar curvature.

\begin{prop}\label{lowcurv}
There exist constants $\eta>0$, $r_0\in(0,1]$ and
$C\geq1$ depending only on $\kappa$ such that for any
$p\in M$ with $R(p)\leq\eta$, we have
\begin{equation}\label{smallRconsequence}
 V_p(r_0)\geq\kappa r_0^4,\qquad
 |\Rm|(p)\leq CR(p).
\end{equation}
\end{prop}

\begin{proof}
Let $\eta_0$ and $r_0$ be the constants given by
Lemma~\ref{surfreg} with $v=\kappa$ and set
$\eta=\min\{\eta_0,1/4\}$.
Fix $p\in M$ with $R(p)\leq\eta$ and let
$H(r)=r^2\sup_{B_g(p,r)}|\Rm|$ for $0<r\leq r_0$
and $H(0)=0$.

If $H(r)=1$ for some $r\in(0,r_0]$, then $V_p(r)\geq\kappa r^4$. By Lemma~\ref{surfreg},
we have $H(r)\leq1/2$, a contradiction.
Hence $H(r)<1$ for all $r\in(0,r_0]$. In particular,
$V_p(r_0)\geq\kappa r_0^4$.

Let $w=f-f(p)$. By Lemma~\ref{surfreg}, $|\nabla f|^2\geq1/2$ on a coordinate ball of uniform radius centered at $p$.
Since $\Ric$ is $J$-invariant, we have
$ |\Ric|^2=\frac12R^2+
 \frac{|\nabla R|^2+R\langle\nabla f,\nabla R\rangle}{1-R}$.
It follows that
\begin{equation}\label{surfaceeq}
 \Div_g\left(e^{-w}(1-R)^{-2}\nabla(e^wR)\right)
 =\frac{LR+2|\Ric|^2}{(1-R)^2}=0.
\end{equation}

By Lemma~\ref{surfreg},
\eqref{surfaceeq} is uniformly elliptic with uniform
$C^k$ bounds on its coefficients for all $k\geq0$.
Applying the Harnack inequality and the interior Schauder
estimates to $e^wR$ in \eqref{surfaceeq}, we obtain
\begin{equation}\label{scalargradient}
 |\nabla R|(p)+|\nabla^2R|(p)\leq CR(p).
\end{equation}
Consequently, we obtain
$|\nabla\Ric|(p)\leq CR(p)$.

Finally, choose an orthonormal basis $\{e,Je,E,JE\}$
of $T_pM$ with $e=\nabla f(p)/|\nabla f|(p)$. Suppose $\{e,Je,E,JE\}=\{e_1,e_2,e_3,e_4\}$. Since $R_{jk}=\nabla_j\nabla_k f$, commuting covariant derivatives gives
\[
R_{ijk}{}^l\nabla_l f
=\nabla_i\nabla_j\nabla_k f
-\nabla_j\nabla_i\nabla_k f=\nabla_iR_{jk}-\nabla_jR_{ik}.
\]
Since $\nabla f=|\nabla f|e$ at $p$, we obtain
\[
R_{ijk}{}^l e_l
=\frac1{|\nabla f|}
\left(\nabla_iR_{jk}-\nabla_jR_{ik}\right).
\]
Consequently,
\[
\left|R_{ijk}{}^l e_l\right|
\leq\frac1{|\nabla f|}
\left(|\nabla_iR_{jk}|+|\nabla_jR_{ik}|\right).
\]
Squaring, summing over $i,j,k$, and using $(a+b)^2\leq2a^2+2b^2$, we obtain
\[
\sum_{i,j,k}\left|R_{ijk}{}^l e_l\right|^2
\leq\frac{2}{|\nabla f|^2}
\left(
\sum_{i,j,k}|\nabla_iR_{jk}|^2
+\sum_{i,j,k}|\nabla_jR_{ik}|^2
\right)
=\frac{4|\nabla\Ric|^2}{|\nabla f|^2}.
\]
At $p$, we obtain 
\[
 |\Rm(\cdot,\cdot,\cdot,Je)|
 =|\Rm(\cdot,\cdot,\cdot,e)|
 \leq\frac{2|\nabla\Ric|}{|\nabla f|}
 \leq CR(p).
\]
Moreover, 
\[
 |\Rm(E,JE,E,JE)|
 \leq|\Ric(E,E)|+|\Rm(E,e,E,e)|+|\Rm(E,Je,E,Je)|
 \leq CR(p).
\]
Thus $|\Rm|(p)\leq CR(p)$, which completes the proof.
\end{proof}

\subsection{Proof of Theorem~\ref{surface}}
\begin{proof}[Proof of Theorem~\ref{surface}]
Let $\eta$, $r_0$ and $C$ be given by
Proposition~\ref{lowcurv}. Fix $t_0=8/\eta$.
By Lemma~\ref{lem:heat-moment}, there exists a constant
$D\geq\max\{r_0,\eta^{-1/2}\}$ such that for any $x\in M$,
\[
 \int_{B_g(x,D)}u(t_0,x,y)\,d\mu(y)
 \geq1-\frac{C_0(t_0+t_0^2)}{D^2}\geq\frac12.
\]
It follows from \eqref{eq:fisher-bound} that
\[
 \frac12\inf_{B_g(x,D)}R
 \leq P_{t_0}R(x)\leq\frac{2}{t_0}=\frac{\eta}{4}.
\]
Hence there exists $p\in B_g(x,D)$ with $R(p)\leq\eta$.
Since $B_g(p,r_0)\subset B_g(x,2D)$, by
Proposition~\ref{lowcurv}, we have
$V_x(2D)\geq V_p(r_0)\geq\kappa r_0^4$.

For any $0<r\leq2D$, it follows from
\eqref{relativevolume} that
\[
 V_x(r)\geq e^{-4D}\left(\frac{r}{2D}\right)^4
 V_x(2D)\geq\kappa_0r^4,
\]
where $\kappa_0=\kappa e^{-4D}(r_0/(2D))^4$.

For $r>2D$, suppose that $\sup_{B_g(x,r)}R\leq r^{-2}$.
Since $r^{-2}<\eta$, by Proposition~\ref{lowcurv},
we have
\[
 \sup_{B_g(x,r)}|\Rm|
 \leq C\sup_{B_g(x,r)}R\leq Cr^{-2}.
\]
By the $\kappa$-noncollapsing assumption, we obtain
\[
 V_x(r)\geq V_x(r/\sqrt C)
 \geq\kappa C^{-2}r^4.
\]
Thus $(M,g)$ is strongly $\kappa'$-noncollapsed on all
scales with $\kappa'=\min\{\kappa_0,\kappa C^{-2}\}$.
By Theorem~\ref{thm}, we have $\Ric\equiv0$ which is a contradiction.
\end{proof}

\appendix

\section{Collapsing and noncollapsing of product Ricci solitons}\label{sec:examples}

In this appendix, we will show that the dimension restriction in Theorem~\ref{surface} is sharp. In fact, we will construct a product soliton, which is $\kappa$-noncollapsed,
but is not strongly $\kappa'$-noncollapsed. We  first introduce a lemma.

\begin{lemma}\label{boundedradius}
Let $(M^m,g)$ be a complete Riemannian manifold
with bounded curvature and uniformly positive
injectivity radius. Suppose that there exist
constants $a,D>0$ such that
\[
 \sup_{B_g(p,D)}|\Rm|\geq a
\]
for any $p\in M$. Then $(M,g)$ is
$\kappa$-noncollapsed on all scales for some
$\kappa>0$.
\end{lemma}

\begin{proof}
Suppose that $p\in M$ and $r>0$ satisfy
$\sup_{B_g(p,r)}|\Rm|\leq r^{-2}$.
If $r\geq D$, then $a\leq r^{-2}$.
Thus $r\leq L:=\max\{D,a^{-1/2}\}$.

Since $(M,g)$ has bounded curvature and uniformly
positive injectivity radius, there exist constants
$v>0$ and $0<r_0\leq L$ such that
$V_p(r)\geq vr^m$ for any $p\in M$ and
$0<r\leq r_0$. For $r_0<r\leq L$, we have
\[
 \frac{V_p(r)}{r^m}
 \geq\frac{V_p(r_0)}{L^m}
 \geq v\left(\frac{r_0}{L}\right)^m.
\]
This proves the lemma.
\end{proof}

In particular, let $(P,g_P)$ be a complete
Riemannian manifold with bounded curvature and
uniformly positive injectivity radius, and let
$(N,h)$ be a compact connected nonflat Riemannian
manifold. Then $(P\times N,g_P+h)$ is
$\kappa$-noncollapsed on all scales for some
$\kappa>0$. Indeed, put $a=\max_N|\Rm_h|>0$
and fix $D>\operatorname{diam}_hN$.
For any $p=(x,y)\in P\times N$, we have
$\{x\}\times N\subset B_g(p,D)$ and hence
$\sup_{B_g(p,D)}|\Rm|\geq a$.
The assertion follows from
Lemma~\ref{boundedradius}.

Let $(\Sigma,g_\Sigma)$ be Hamilton's cigar soliton
\cite{Hamilton} and $(N^d,h)$ be a compact connected
nonflat Ricci-flat manifold. For any integer $k\geq0$,
consider the product manifold
\begin{equation}\label{product}
 M=\Sigma\times N\times\mathbb R^k,\qquad
 g=g_\Sigma+h+g_{\mathrm E},\qquad f=2\log\cosh s,
\end{equation}
where $g_\Sigma=ds^2+\tanh^2s\,d\theta^2$, $s$ is the
distance from the tip of $\Sigma$ and $\theta$ has
period $2\pi$.
Since $\Ric_{g_\Sigma}=\nabla^2_{g_\Sigma}f
=2\operatorname{sech}^2s\,g_\Sigma$, $(M,g,f)$ is a
complete steady gradient Ricci soliton with bounded
curvature and nonnegative Ricci curvature. Moreover,
\[
 R=4\operatorname{sech}^2s>0,\qquad R+|\nabla f|^2=4.
\]
If $(N,h)$ is K\"ahler and $k$ is even, then $(M,g)$
is K\"ahler.

The following proposition shows that $(M,g,f)$ is the desired soliton.

\begin{prop}\label{productlemma}
The manifold $(M,g)$ in \eqref{product} is
$\kappa$-noncollapsed on all scales for some $\kappa>0$,
but is not strongly $\kappa'$-noncollapsed for any
$\kappa'>0$.
\end{prop}

\begin{proof}
Since the cigar soliton has bounded curvature
and uniformly positive injectivity radius,
the same is true of
$(\Sigma\times\mathbb R^k,g_\Sigma+g_{\mathrm E})$.
Thus the $\kappa$-noncollapsing property follows
from Lemma~\ref{boundedradius} and the observation
following it.

On the other hand, fix $y\in N$ and let
$p_r=(x_r,y,0)$ with $s(x_r)=2r$. Then
\[
 B_g(p_r,r)\subset(r,3r)\times S^1\times N
 \times B_{\mathbb R^k}(0,r).
\]
Let $V=\Vol(N)$ and let $\omega_k$ denote the
volume of the unit ball in $\mathbb R^k$,
with $\omega_0=1$.
Since $R=4\operatorname{sech}^2s$ and $\tanh s\leq1$,
for all sufficiently large $r$, we have
\begin{equation}\label{productcollapse}
 \sup_{B_g(p_r,r)}R\leq16e^{-2r}\leq r^{-2},
 \qquad
 \frac{V_{p_r}(r)}{r^{d+k+2}}
 \leq\frac{4\pi V\omega_k}{r^{d+1}}\to0.
\end{equation}
Thus $(M,g)$ is not strongly $\kappa'$-noncollapsed
for any $\kappa'>0$.
\end{proof}

\bibliographystyle{amsplain}
\bibliography{references}
\end{document}